\documentclass[11pt]{article}
\usepackage[a4paper,margin=2.5cm]{geometry}
\usepackage[numbers, comma]{natbib}
\usepackage{float}
\usepackage{amssymb}
\usepackage{amsthm}
\usepackage{amsmath}
\usepackage{titletoc}
\usepackage{mathrsfs}
\usepackage[colorlinks, allcolors=blue]{hyperref}
\usepackage{amsfonts}
\usepackage{graphicx}
\usepackage[linesnumbered, ruled, vlined]{algorithm2e}
\usepackage{esint}
\usepackage{bbm}
\usepackage{mathtools}
\usepackage[shortlabels]{enumitem}
\usepackage{authblk}

\numberwithin{equation}{section}
\numberwithin{figure}{section}

\theoremstyle{plain}
\newtheorem{thm}{Theorem}[section]
\newtheorem{cor}[thm]{Corollary}
\newtheorem{lem}[thm]{Lemma}
\newtheorem{prop}[thm]{Proposition}

\theoremstyle{definition}
\newtheorem{defn}[thm]{Definition}
\newtheorem{asmp}[thm]{Assumption}
\newtheorem{rmk}[thm]{Remark}
\newtheorem{exam}[thm]{Example}

\newcommand{\1}{\mathbbm{1}}

\newcommand{\mc}{\operatorname{Maxcut}}
\newcommand{\dom}{\operatorname{Dom}}

\newcommand{\E}{E}
\newcommand{\D}{\mathbf{D}}
\renewcommand{\P}{P}
\newcommand{\G}{\mathbf{G}}

\newcommand{\md}{\mathop{}\mathopen\mathrm{d}}
\renewcommand{\mod}{\mathop{\rm{mod}}}

\newcommand{\law}{\mathop{\rm{Law}}}

\title{Local-Global Convergence and Optimal Control on Graphings}
\author[]{Yifan Jiang}
\author[]{Eyal Neuman}
\author[]{Sturmius Tuschmann}
\affil[]{Department of Mathematics, Imperial College London}

\date{}

\begin{document}
\maketitle
\begin{abstract}
	We study optimization and decentralized stochastic control problems on large sparse graphs, with graphings serving as the limiting objects under local-global convergence.
	For a broad class of graph optimization problems whose objective aggregates local costs, we prove convergence of the optimal values to their graphing counterparts and derive first-order optimality conditions for the limiting problem.
	This convergence applies to independence, maximum-cut, and dominating-set densities.
	We then extend the framework to controlled diffusions whose dynamics and information are local to each vertex, while interactions between neighboring vertices enter through the running and terminal costs.
	In this setting, we establish convergence of the optimal values under local-global convergence and derive a stochastic maximum principle for the limiting graphing control problem.
\end{abstract}

\begin{description}
	\item[Mathematics Subject Classification (2020):]  05C80, 49J21, 90C40, 93E20
	\item[Keywords:]   stochastic control, sparse graphs, graphings, local-global convergence, graph optimization, stochastic maximum principle, large-network limits
\end{description}

\tableofcontents

\section{Introduction}
Large-scale network stochastic control problems arise in systems composed of many interacting agents whose dynamics and objectives are coupled through an underlying interaction graph. In such models, the state and control at a given node may affect not only its own evolution and performance criterion, but also the local environment and the behavior of neighboring nodes through the network structure. Examples of such problems arise in a variety of applications, including autonomous driving \cite{hang2020human}, real-time bidding \cite{sayedi2018real}, and dynamic production management \cite{leng2005game}. The mathematical analysis of these problems is challenging, as it must simultaneously account for heterogeneous interactions, stochastic dynamics, large-population effects, and nonlinear feedback between individual decisions and the surrounding system.

In recent years, significant progress has been made in the analysis of large stochastic systems with dense interaction structures, often through graphon-based methods; see, for instance, \cite{aurell2022stochastic,caines2019graphon,caines2021graphon,carmona2022stochastic,CoppiniDeCrescenzoPham2025Graphon,DeCrescenzoDeFeoPham2026LQ,neuman2024stochastic,neuman2025stochastic,parise2021analysis,parise2023graphon,tangpi2024optimal}. In the dense regime, graph limits yield tractable continuum descriptions of large networked systems via graphons, providing an effective analytical framework for studying control and optimization. However, these methods rely on interaction patterns in which each node interacts with a nonvanishing fraction of the population and are therefore not well suited to sparse networks.

By contrast, many networks of practical interest are sparse, in the sense that each agent interacts directly with only a limited number of neighbors. This sparsity may arise from physical, informational, economic, or technological constraints, and it has a decisive effect on the behavior of the system. In particular, sparse interactions create strong locality in the network structure and prevent the type of averaging that underlies dense-network approximations. As a result, models based on dense limits may fail to capture important qualitative features of large decentralized systems, whereas sparse network models provide a more realistic description of the environments encountered in applications.

The analysis of large sparse networks requires tools that are fundamentally different from those used in the dense setting. A natural notion of convergence for sparse graphs is local weak convergence, introduced by \citet{benjamini2001recurrence} and independently by \citet{aldous2004objective}. This notion captures the asymptotic distribution of rooted neighborhoods around a typical vertex and leads, in the limit, to probability measures on the space of countable, connected, locally finite rooted graphs. Within this framework, unimodular probability measures play the role of canonical limit objects, much as graphons do in the dense regime; see \cite{Aldous2007, benjamini2015unimodular}. Local weak convergence and unimodularity have proved to be highly effective in the study of interacting stochastic systems on sparse graphs; see, among others, \citep{ganguly2024hydrodynamic, guo2025particle, LackerRamananWu2021, LackerRamananWu2023b, lacker2023local, lacker2025marginal, oliveira2019interacting, OliveiraReisStolerman2020, ramananICM}. Recently, they have also been applied to stochastic games on sparse graphs \cite{NeumanTuschmann2026Potential,NeumanTuschmann2026Stochastic}, where a more specialized approach based on graphexon mean-field games has been developed in parallel in \cite{caines2024mean,caines2024sparse,caines2025mean,caines2025mean2,zhang2026mean}.

For stochastic control problems on large networks, that is, when a central planner controls the actions of the agents, local weak convergence alone is often too weak to capture the relevant asymptotic structure. 
To retain this additional information, we adopt the notion of \emph{local-global convergence}, originally developed by \citet{bollobas2011sparse} and \citet{hatami2014limits}. Whereas local weak convergence is, as its name suggests, sensitive only to the local structure of graphs, local-global convergence is a strictly stronger notion that captures both local and global features of the underlying graph sequence. This additional information, obtained by augmenting local neighborhood sampling with graph colorings, allows one to recover the asymptotic behavior of a variety of graph parameters that cannot be determined from the local weak limit alone. The limit objects associated with local-global convergence are given by \emph{graphings}. Unlike local weak limits, graphings retain both local structural information and global features of the graph sequence, making them suitable for studying asymptotic optimization and control problems on large sparse networks. Formally, a graphing is a measurable graph equipped with a probability measure satisfying a mass-transport identity.

Several natural graph parameters are continuous with respect to local-global convergence but fail to be continuous under local weak convergence. Let $(G_n)_{n\geq 1}$ be a sequence of finite graphs converging locally-globally to a graphing $\mathbf{G}$. It is known that the corresponding independence densities converge; see \cite[Chapter~19, Exercise~19.22]{lovasz2012large}. By contrast, local weak convergence alone is insufficient to guarantee this property. Indeed, the explicit construction of Ramanujan graphs by \citet{lubotzky88ramanujan} yields two sequences of graphs with the same local weak limit but different limiting independence densities. An analogous phenomenon occurs for the maximum-cut density and the dominating-set density; see Section~\ref{sec:examples} for the corresponding convergence results.

These examples reveal a common structural feature of a broad class of optimization and control problems: the optimal values may fail to converge as the number of vertices tends to infinity, even when the underlying graph sequence converges locally. The main objective of this work is to develop a general framework that combines local-global convergence with existing control and optimization techniques, in order to address such convergence problems and gain a better understanding of the limiting problem and its solution. Specifically, we consider a setting in which a central planner assigns a control profile to the vertices of the graph, and the resulting performance is evaluated through local objective terms that depend on the control and state of a vertex, together with those of its neighboring vertices. The overall objective is obtained by aggregating these local contributions over all vertices. This local-to-global structure is precisely the one that arises in stochastic control problems on large sparse graphs, where a centralized control policy influences the dynamics and performance of interacting agents through the network structure. Consequently, local-global convergence provides a natural framework for studying the asymptotic behavior of such control problems. In the following, we provide more details on the steps taken in the construction of this framework.

We introduce a general graph optimization problem and its graphing counterpart, and establish their stability under local-global convergence. In particular, we prove the convergence of the optimal values of finite graph optimization problems to the optimal value of the corresponding graphing optimization problem in Theorem~\ref{thm:value-conv}, providing a general criterion for the convergence of graph parameters under local-global convergence. We further derive first-order optimality conditions for graphing optimization problems in Proposition~\ref{prop:first-variation-static} under suitable regularity assumptions. Throughout, we consider graphs with uniformly bounded degrees. Finally, we prove the convergence of the dominating-set density under local-global convergence as an application of our general graphing optimization theorem.

We then extend the static optimization framework to a dynamic decentralized stochastic control problem on sparse graphs, allowing for nonlinear state dynamics with controls entering both the drift and diffusion coefficients. The objective couples neighboring nodes through the network structure, while each control is adapted only to the information available at its own node. Our main result establishes the convergence of the value functions under local-global convergence. Specifically, if a sequence of finite graphs converges locally-globally to a graphing, then the corresponding optimal values converge to the optimal value of the limiting graphing problem; see Theorem~\ref{thm-control-conv}. The proof relies on a relaxed formulation of the control problem, which provides the compactness needed to pass to the limit. Finally, we derive first-order optimality conditions in the form of a stochastic maximum principle; see Theorem~\ref{thm-necessary-mp}.

\noindent\textbf{Organization of the paper.}
In Section~\ref{sec-pre}, we introduce the necessary preliminaries on graph limits and graphings. Section~\ref{sec:examples} presents several examples illustrating that natural graph parameters are preserved under local-global convergence but not under local weak convergence. In Section~\ref{sec:graphing-optimization}, we study graph optimization problems and their graphing counterparts. In Section~\ref{sec-graph-control}, we extend the static optimization framework to a dynamic stochastic control setting and derive first-order optimality conditions in the form of a stochastic maximum principle. Finally, Sections~\ref{sec:proofs-examples}--\ref{sec:proofs-graph-control} are devoted to the proofs of the main results.

\section{Preliminaries}\label{sec-pre}
In this section, we introduce the basic concepts of bounded-degree graphs, graphings, and their local and local-global topologies.
Local and local-global convergence are formulated within the same framework of colored local statistics, and local convergence corresponds to the special case where all vertices have the same color. Most of the definitions and results of this section can be found in \cite{hatami2014limits} and in Chapters 18--19 of \cite{lovasz2012large}. 
In the following, we fix an integer \(D\in\mathbb N\), which will serve as a uniform degree bound.

\subsection{Graphs and graphings}
Throughout, we work with graphs \(G=(V,E)\), where \(V\) is a finite or
infinite vertex set and \(E\subseteq V\times V\) is a symmetric, irreflexive adjacency relation.
Thus, \((u,v)\in E\) if and only if \((v,u)\in E\), and \((v,v)\notin E\).
All graphs are simple and have degrees bounded by the fixed integer \(D\).
To distinguish adjacency pairs from undirected edges,
we write
\[
	E_{\mathrm{un}}(G):=\bigl\{\{u,v\}:(u,v)\in E\bigr\}.
\]
For a finite graph, its number of undirected edges is therefore
\[
	|E_{\mathrm{un}}(G)|=\frac{|E|}{2}
	=\frac{1}{2}\sum_{v\in V}\deg_G(v).
\]
For \(v\in V\), let \(N_G(v):=\{u\in V:(u,v)\in E\}\) be its set of
neighbors, and write \(u\sim v\) when \(u\in N_G(v)\).
We denote the vertices in the connected component of \(v\) by \(C_G(v)\).
For \(u,v\in V\), let \(d_G(u,v)\) be their graph distance, with
\(d_G(u,v)=\infty\) when they lie in different connected components.
A rooted graph is a pair \((G,o)\) consisting of a graph \(G=(V,E)\) and a distinguished vertex \(o\in V\), called the root.
For a rooted graph \((G,o)\) and \(r\in\mathbb{Z}_{+}\), we write \(B_r(G,o)\) for the rooted induced subgraph consisting of all vertices \(v\in V\) satisfying \(d_G(o,v)\leq r\).

We next introduce graphings, which will serve as the limiting objects for the graph sequences considered below.
Let \((V,\mathcal B)\) be a standard Borel space and let \(\mathbf G\) be a graph with vertex set \(V(\mathbf G)=V\).
We call \(\mathbf G\) a Borel graph if its edge set satisfies \(E(\mathbf G)\in\mathcal B\otimes\mathcal B\).

\begin{defn}\label{def:graphing}
	Let \(\mu\) be a Borel probability measure on \((V,\mathcal B)\).
	A graphing \(\mathbf G=(V,E,\mu)\) is a Borel graph with degrees bounded by \(D\) such that
	\begin{equation}\label{eq:graphing}
		\int_A e(v,B)\mu(\md v)=\int_B e(v,A)\mu(\md v)
	\end{equation}
	holds for all measurable sets \(A,B\subseteq V\), where \(e(v,S):=\#\{u\in S:u\sim v\}\) denotes the number of neighbors of \(v\) contained in \(S\subseteq V\).
\end{defn}

Every finite graph \(G=(V,E)\) can be viewed as a graphing by equipping its vertex set with the uniform probability measure
\[
	\mu_G:=\frac{1}{|V|}\sum_{v\in V}\delta_v.
\]
In this case, \eqref{eq:graphing} reduces to the elementary identity that the number of edges from \(A\) to \(B\) equals the number of edges from \(B\) to \(A\).

We will repeatedly use the following equivalent form of \eqref{eq:graphing}, usually referred to as the mass-transport identity.
For every nonnegative measurable function \(F:V\times V\to[0,\infty]\), \begin{equation}\label{eq:graphing-mtp}
	\int_V\sum_{u\sim v}F(v,u)\mu(\md v)=\int_V\sum_{u\sim v}F(u,v)\mu(\md v).
\end{equation}
The same identity holds for real-valued measurable functions \(F:V\times V\to\mathbb{R}\) whenever
\[
	\int_V\sum_{u\sim v}|F(v,u)|\mu(\md v)<\infty.
\]

\subsection{Colored local statistics}
We now introduce colored rooted graphs and their local statistics, which will allow us to formulate local and local-global convergence within the same framework.
Let \(C\) be a finite set of colors.
A \(C\)-coloring of a finite graph \(G=(V,E)\) is a map \(c:V\to C\), and the pair \((G,c)\) is called a \(C\)-colored finite graph.
We write \(k(G,C)\) for the set of all \(C\)-colorings of \(G\).
Analogously, a \(C\)-coloring of a graphing \(\mathbf{G}=(V,E,\mu)\) is a Borel measurable map \(c:V\to C\).
We write \(k(\mathbf{G},C)\) for the set of all \(C\)-colorings of \(\mathbf{G}\).

A \(C\)-colored rooted graph \((G,o,c)\) consists of a rooted graph \((G,o)\) together with a \(C\)-coloring \(c:V(G)\to C\).
Two \(C\)-colored rooted graphs \((G,o,c)\) and \((G',o',c')\) are said to be isomorphic if there exists a rooted graph isomorphism \(\varphi:(G,o)\to(G',o')\) such that \(o'=\varphi(o)\) and \(c=c'\circ\varphi\).
For \(r\in\mathbb{Z}_{+}\), denote by \(\mathcal U_{r,C}\) the finite set of isomorphism classes of \(C\)-colored rooted graphs of radius at most \(r\) with degrees bounded by \(D\).
We note that \(\mathcal U_{r,C}\) is a finite set.
We equip \(\mathscr{P}(\mathcal U_{r,C})\) with the total variation distance
\[
	d_{\mathrm{TV}}(\nu,\nu'):=\frac{1}{2}\sum_{\alpha\in\mathcal U_{r,C}}|\nu(\alpha)-\nu'(\alpha)|.
\]
We denote by \(d_{\mathrm H}\) the corresponding Hausdorff distance between nonempty subsets of \(\mathscr P(\mathcal U_{r,C})\). For a \(C\)-colored finite graph \((G,c)=(V,E,c)\), we define its induced radius-\(r\) local statistics by
\begin{equation}\label{eq:colored-local-statistics}
	\mathcal E_{r,c}(G):=\frac{1}{|V|}\sum_{v\in V}\delta_{[B_r(G,v,c)]}\in\mathscr P(\mathcal U_{r,C}),
\end{equation}
where \([B_r(G,v,c)]\in\mathcal U_{r,C}\) denotes the isomorphism class of the \(C\)-colored rooted graph obtained from the \(r\)-ball in \(G\) around \(v\), with the coloring induced by \(c\). Analogously, for a \(C\)-colored graphing \((\mathbf G,c)=(V,E,\mu,c)\), we define
\begin{equation}\label{eq:colored-local-statistics-graphing}
	\mathcal E_{r,c}(\mathbf G):=\int_V\delta_{[B_r(\mathbf G,v),c]}\,\mu(\md v)\in\mathscr P(\mathcal U_{r,C}),
\end{equation}
where \([B_r(\mathbf G,v),c]\in\mathcal U_{r,C}\) denotes the corresponding isomorphism class of the \(C\)-colored rooted \(r\)-ball around \(v\). Thus, \(\mathcal E_{r,c}(G)\) is the empirical distribution of the colored \(r\)-neighborhood around a uniformly chosen vertex of \(G\).
Similarly, \(\mathcal E_{r,c}(\mathbf G)\) is the empirical distribution of the colored \(r\)-neighborhood around a vertex sampled according to \(\mu\). For a finite graph or graphing \(H\), we collect all radius-\(r\) local statistics induced by \(C\)-colorings in the set
\begin{equation}\label{eq:colored-profile}
	\mathcal Q_{r,C}(H):=\overline{\{\mathcal E_{r,c}(H):c\in k(H,C)\}}\subseteq\mathscr P(\mathcal U_{r,C}),
\end{equation}
where the closure is taken in \(\mathscr P(\mathcal U_{r,C})\).
For a finite graph \(G\), the set \(\{\mathcal E_{r,c}(G):c\in k(G,C)\}\) is finite, and the closure in \eqref{eq:colored-profile} is redundant.

\subsection{Local and local-global convergence}

We now introduce local and local-global convergence, which characterize the limiting behavior of large sparse graphs.
The notion of local convergence corresponds to observing the graph with a single color, whereas local-global convergence considers the local statistics induced by all finite colorings.

\begin{defn}\label{def:local-global-convergence}
	Let \((G_n)_{n\geq 1}\) be a sequence of finite graphs with degrees bounded by \(D\), and let \(\mathbf G\) be a graphing.
	\begin{enumerate}[(i)]
		\item We say that \((G_n)_{n\geq 1}\) converges locally to \(\mathbf G\) if, for every \(r\in\mathbb{Z}_{+}\),
		      \[
			      d_{\mathrm H}\bigl(\mathcal Q_{r,\{\ast\}}(G_n),\mathcal Q_{r,\{\ast\}}(\mathbf G)\bigr)\longrightarrow0.
		      \]
		\item We say that \((G_n)_{n\geq 1}\) converges locally-globally to \(\mathbf G\) if, for every \(r\in\mathbb{Z}_{+}\) and every finite color set \(C\),
		      \[
			      d_{\mathrm H}\bigl(\mathcal Q_{r,C}(G_n),\mathcal Q_{r,C}(\mathbf G)\bigr)\longrightarrow0.
		      \]
	\end{enumerate}
\end{defn}

The notion in Definition~\ref{def:local-global-convergence}(i) agrees with the usual local weak convergence of bounded-degree graphs introduced by \citet{benjamini2001recurrence} and \citet{aldous2004objective}.
Indeed, when \(C=\{\ast\}\) consists of a single color, there is only one possible coloring of a graph or graphing \(H\), and therefore
\[
	\mathcal Q_{r,\{\ast\}}(H)=\{\mathcal E_{r,\ast}(H)\}.
\]
Consequently, local convergence is equivalent to convergence of the distributions of the rooted \(r\)-neighborhoods around uniformly sampled vertices for every \(r\in\mathbb{Z}_{+}\).

Local-global convergence was introduced by \citet{bollobas2011sparse} and \citet{hatami2014limits} as a refinement of local convergence that additionally retains information encoded through finite vertex colorings.
In particular, local-global convergence implies local convergence by taking \(C=\{\ast\}\).
The additional colorings allow local-global convergence to distinguish graph sequences that have the same uncolored local statistics but differ in global structural properties. This additional information is precisely what will be needed for the optimization and control problems considered below.
Indeed, after approximating a control profile by a finite-valued control, the resulting control can be identified with a finite vertex coloring.

\section{Examples} \label{sec:examples}
The following examples illustrate that several natural graph parameters are preserved under local-global convergence, but are not preserved under local convergence alone.
\subsection{Independence density}
We first consider the independence density.
\begin{defn}
	Let \(G=(V,E)\) be a finite graph. Its independence density is defined by
	\begin{equation*}
		\alpha(G):= \frac{1}{|V|}\sup \{|H|: H\subseteq V,\  (u,v) \notin E \text{ for all } u,v\in H\}.
	\end{equation*}
	Similarly, for a graphing \(\G=(V,E,\mu)\), we define
	\begin{equation*}
		\alpha(\G):=\sup \{\mu(H): H\subseteq V \text{ measurable},\  (u,v) \notin E \text{ for all } u,v\in H\}.
	\end{equation*}
\end{defn}
These definitions are compatible when a finite graph is viewed as a graphing equipped with the uniform probability measure.

Let \((G_n)_{n\geq 1}\) be a sequence of finite graphs converging locally-globally to a graphing \(\G\). It is known that the corresponding independence densities converge; see \cite[Chapter 19, Exercise 19.22]{lovasz2012large}. In particular,
\begin{equation*}
	\lim_{n\to \infty}\alpha(G_n)=\alpha(\G).
\end{equation*}
The following example shows that local-global convergence cannot, in general, be replaced by local convergence.

\begin{exam}\label{ex:independence-density}
	\citet{lubotzky88ramanujan} construct an explicit family of Ramanujan graphs. This construction yields two sequences of graphs with the same local limit but different limiting independence densities.
	We fix a prime \(p\equiv 1 \pmod 4\) and let \(q>2p\) range over primes with \(q\equiv 1 \pmod 4\).
	Choose \(i\in \mathbb{F}_{q}\)  satisfying \(i^{2}\equiv -1 \pmod q\).
	Define
	\begin{equation*}
		S_{q}= \biggl\{\begin{pmatrix}a_{0}+a_{1}i & a_{2}+a_{3}i \\-a_{2}+ a_{3}i &a_{0}-a_{1}i\end{pmatrix}: a_{0}^{2}+a_{1}^{2}+a_{2}^{2}+a_{3}^{2}=p,\ a_{0} \text{ odd and } a_{1},a_{2},a_{3} \text{ even}\biggr\}.
	\end{equation*}
	It is known that \(S_q\) is symmetric and that \(|S_q|=p+1\).
	If the Legendre symbol \(\big(\frac{q}{p}\big)=-1\), define a graph \(G_q\) with vertex set
	\[
		V_q=\mathrm{PGL}_{2}(\mathbb{F}_{q})
	\]
	by joining \(u,v\in V_q\) whenever there exists \(s\in S_q\) such that \(u=sv\). Then \(G_q\) is a \((p+1)\)-regular bipartite graph, and therefore
	\[
		\alpha(G_q)\geq \frac12.
	\]
	If, on the other hand, \(\big(\frac{q}{p}\big)=1\), define \(G_q'\) by taking
	\[
		V_q'=\mathrm{PSL}_{2}(\mathbb{F}_{q})
	\]
	and joining \(u',v'\in V_q'\) whenever there exists \(s\in S_q\) such that \(u'=sv'\). It was shown in \cite[Section 1]{lubotzky88ramanujan} that
	\[
		\alpha(G_q')\leq \frac{2\sqrt{p}}{p+1}.
	\]
	In both cases, as \(q\to\infty\), the corresponding graph sequences converge locally to the \((p+1)\)-regular tree. However, for \(p\geq 17\), the limiting independence densities do not agree.
\end{exam}
The following proposition shows that one can reformulate the independence density as an optimization problem.
Crucially, Example~\ref{ex:independence-density} therefore shows that local convergence alone does not guarantee convergence of the associated optimal values, while local-global convergence does.
\begin{prop}\label{prop:independence}
	For every  graphing \(\mathbf{G}=(V,E,\mu)\), it holds that
	\begin{equation*}
		\alpha(\mathbf{G})= \sup_{a:V\to \{0,1\}}\int_{V}(1-a_{v})\prod_{u\sim v}a_{u}\mu(\md v),
	\end{equation*}
	where the supremum is over measurable controls. In particular, for every finite graph \(G=(V,E)\),
	\begin{equation*}
		\alpha(G) = \sup_{a\in\{0,1\}^{V}} \frac{1}{|V|} \sum_{v\in V} (1-a_v)\prod_{u\sim v}a_u .
	\end{equation*}
\end{prop}
The same identity remains valid if we replace the range of the control \(\{0,1\}\) with \([0,1]\).
Indeed, the objective is affine in each coordinate, so optimizing one coordinate at a time shows that a maximizer may be chosen in \(\{0,1\}^V\). The proof of Proposition~\ref{prop:independence} is deferred to Section~\ref{sec:proofs-examples}.

\subsection{Maximum-cut density}

We next consider the maximum number of cut edges per vertex.

\begin{defn}
	Let \(G=(V,E)\) be a finite graph. For
	\(H\subseteq V\), let \(H^c:=V\setminus H\) and define
	\[
		E(H,H^c):=\{(u,v)\in E:u\in H,\ v\in H^c\}.
	\]
	This set contains exactly one ordered pair for each undirected edge
	crossing the cut. The maximum-cut density is
	\[
		\mc(G):=\frac{1}{|V|}\max_{H\subseteq V}|E(H,H^c)|.
	\]
	For a graphing \(\G=(V,E,\mu)\), define
	\[
		\mc(\G):=\frac12\sup_{H\subseteq V}
		\int_V\sum_{u\sim v}|\1_H(u)-\1_H(v)|\,\mu(\md v),
	\]
	where the supremum is over measurable sets \(H\).
\end{defn}
The factor \(1/2\) compensates for counting each crossing edge at both
endpoints. Hence the definitions agree when a finite graph is equipped
with the uniform probability measure. The normalization is by the number
of vertices: in particular, a finite \(d\)-regular bipartite graph has
maximum-cut density \(d/2\). If \((G_n)_{n\geq1}\) converges locally-globally to a graphing \(\G\), then
\[
	\lim_{n\to\infty}\mc(G_n)=\mc(\G);
\]
see \cite[Chapter 19, Exercise 19.22]{lovasz2012large}.
Local convergence alone does not imply this conclusion, as the following deterministic example shows.

\begin{exam}\label{ex:maxcut-density}
	Fix a prime \(p\equiv1\pmod4\). Consider the two families of
	\((p+1)\)-regular graphs  from Example~\ref{ex:independence-density}: the bipartite graphs \(G_q\), indexed by
	sufficiently large primes \(q\equiv1\pmod4\) with
	\(\bigl(\frac{q}{p}\bigr)=-1\), and the non-bipartite Ramanujan graphs
	\(G_q'\), indexed by such primes with
	\(\smash{\bigl(\frac{q}{p}\bigr)=1}\).
	Both index sets are infinite, and both families have girth tending to
	infinity as \(q\to\infty\) through their respective index sets.
	Consequently, both converge locally to the \((p+1)\)-regular tree.
    Since \(G_q\) is bipartite, we have
	\[
		\mc(G_q)=\frac{|E_{\mathrm{un}}(G_q)|}{|V(G_q)|}=\frac{p+1}{2}.
	\]
	For \(G_q'\), let \(A_q'\) be its adjacency matrix and put
	\(N_q:=|V(G_q')|\). The Ramanujan bound and non-bipartiteness give
	\[
		\lambda_{\min}(A_q')\geq-2\sqrt p.
	\]
	Given \(H\subseteq V(G_q')\), set \(\sigma_v:=2\1_H(v)-1\).
	Summing over unordered edges, we obtain
	\begin{align*}
		|E(H,H^c)| & =\frac12\sum_{\{u,v\}\in E_{\mathrm{un}}(G_q')}(1-\sigma_u\sigma_v) \\
		           & =\frac{|E_{\mathrm{un}}(G_q')|}{2}-\frac14\sigma^\top A_q'\sigma    \\
		           & \leq\frac{p+1+2\sqrt p}{4}\,N_q,
	\end{align*}
	where we used \(\|\sigma\|_2^2=N_q\) and
	\(|E_{\mathrm{un}}(G_q')|=(p+1)N_q/2\).
	Maximizing over \(H\) yields
	\[
		\limsup_{q\to\infty}\mc(G_q')\leq\frac{p+1+2\sqrt p}{4}<\frac{p+1}{2}=\lim_{q\to\infty}\mc(G_q).
	\]
	Each limit is taken through the relevant prime index set.
	Thus, this gives a deterministic locally convergent sequence whose maximum-cut densities do not converge.
\end{exam}

The maximum-cut density also admits the following optimization representation.

\begin{prop}\label{prop:maxcut}
	For every graphing \(\mathbf G=(V,E,\mu)\),
	\[
		\mc(\mathbf G)=\frac12\sup_{a:V\to\{0,1\}}
		\int_V\sum_{u\sim v}
		\bigl[a_u(1-a_v)+a_v(1-a_u)\bigr]\,\mu(\md v),
	\]
	where the supremum is over measurable controls. In particular, for
	every finite graph \(G=(V,E)\),
	\[
		\mc(G)=\frac{1}{2|V|}\max_{a\in\{0,1\}^{V}}
		\sum_{v\in V}\sum_{u\sim v}
		\bigl[a_u(1-a_v)+a_v(1-a_u)\bigr].
	\]
\end{prop}
The proof of Proposition~\ref{prop:maxcut} is deferred to Section~\ref{sec:proofs-examples}.

\subsection{Dominating-set density}

Another classical parameter in graph theory is the domination number, defined as the minimum cardinality of a dominating set; see \cite{haynes2023domination}. We consider its normalized counterpart, which we refer to as the dominating-set density. In contrast to the previous
two examples, we do not employ here a pre-existing local-global convergence
result for this parameter. Instead, the convergence of the dominating-set
density under local-global convergence will be obtained later in Section~\ref{sec:graphing-optimization} as an application of our general graphing optimization theorem.

\begin{defn}
	Let \(G=(V,E)\) be a finite graph. Its dominating-set density is defined by
	\[
		\dom(G) := \frac{1}{|V|} \min\{|S|:S\subseteq V \text{ is a dominating set}\},
	\]
	where \(S\subseteq V\) is called dominating if every vertex \(v\in V\) either
	belongs to \(S\) or has a neighbor in \(S\). For a graphing \(\G=(V,E,\mu)\), we define
	\[
		\dom(\G) :=  \inf\{\mu(S):S\subseteq V \text{ is measurable and dominating } \mu\text{-a.e.}\},
	\]
	where \(S\) is dominating \(\mu\)-a.e. if
	\[
		\1_S(v)+\sum_{u\sim v}\1_S(u)\geq 1, \quad \text{for } \mu\text{-a.e. }v\in V.
	\]
\end{defn}
These definitions are compatible when a finite graph is viewed as a graphing
equipped with the uniform probability measure. The following example shows that, as in the
previous two cases, the dominating-set density is not determined by local
convergence alone.

\begin{exam}\label{ex:dominating-density}
	We construct two deterministic sequences of 3-regular graphs with the
	same local limit and separated dominating-set densities. Write
	\(T_3\) for the rooted infinite \(3\)-regular tree.
	For $n\in\mathbb N$, let \(\widehat L_n\) be a random \(n\)-lift of the complete 4-graph \(K_4\): its vertex set is \(V(K_4)\times[n]\), and for each undirected edge \(\{u,v\}\in E_{\text{un}}(K_4)\), the corresponding fibers \(\{u\}\times[n]\) and \(\{v\}\times[n]\) are joined by an independently and uniformly chosen perfect matching. Since \(K_4\) is \(3\)-regular, every such lift is \(3\)-regular. Fix \(r\geq1\). By \cite[Lemma~5.2]{backhausz2019entropy}, with probability tending to one, the \(r\)-neighborhoods of all but at most \(\varepsilon_n n\) edges of \(\widehat L_n\) are trees, where \(\varepsilon_n=O(1/\log n)\). Thus, the \(r\)-neighborhoods of all but \(o(n)\) vertices are trees as well. Since \(\widehat L_n\) is \(3\)-regular, every \(r\)-neighborhood that is a tree is isomorphic to the corresponding
    \(r\)-neighborhood of \(T_3\). Hence, since \(|V(\widehat L_n)|=4n\), while with probability tending to one at most \(o(n)\) vertices have a non-tree \(r\)-neighborhood,
    \[
     \frac{1}{4n}\sum_{v\in V(\widehat L_n)}
     \1_{\{B_r^{\widehat L_n}(v)\cong B_r^{T_3}(o)\}}
     \xlongrightarrow{\mathbb P}1.
    \]
    Thus, by the criterion for local convergence in probability
    \cite[Definition~2.11, Theorem~2.15]{van2024random},
    \(\widehat L_n\) converges locally in probability to \(T_3\).

	Let \(\widehat G_n\) be a uniformly random simple \(3\)-regular graph on
\(4n\) labeled vertices. By \cite[Theorem~2.17]{van2024random},
\(\widehat G_n\) converges locally in probability to \(T_3\). Moreover, by
\cite{molloy1995dominating},
\[
    \mathbb P\bigl(\dom(\widehat G_n)\geq 0.2636\bigr)\longrightarrow 1.
\]
We now select deterministic realizations of the two random graph
sequences. For a finite graph \(H\) and \(r\geq 1\), write
\[
    p_r(H)
    :=\frac{1}{|V(H)|}
      \sum_{v\in V(H)}
      \1_{\{B_r^H(v)\cong B_r^{T_3}(o)\}}.
\]
By the local convergence in probability of \(\widehat L_n\) and
\(\widehat G_n\), for every \(k\geq1\),
\[
    \mathbb P\left(
        \min_{1\leq r\leq k}p_r(\widehat L_n)\geq 1-\frac1k
    \right)\longrightarrow1
\]
and
\[
    \mathbb P\left(
        \min_{1\leq r\leq k}p_r(\widehat G_n)\geq 1-\frac1k,
        \ \dom(\widehat G_n)\geq0.2636
    \right)\longrightarrow1.
\]
Hence we may choose an increasing sequence \(n_k\to\infty\) and
deterministic realizations \(L_k\) of \(\widehat L_{n_k}\) and \(G_k\)
of \(\widehat G_{n_k}\) for which
\[
    \min_{1\leq r\leq k}p_r(L_k)\geq1-\frac1k,
    \qquad
    \min_{1\leq r\leq k}p_r(G_k)\geq1-\frac1k,
    \qquad
    \dom(G_k)\geq0.2636.
\]
For every fixed \(r\), it follows that
\(p_r(L_k)\to1\) and \(p_r(G_k)\to1\), so both deterministic
sequences converge locally to \(T_3\). Now fix \(v_0\in V(K_4)\). The fiber
\[
    F_k:=\{v_0\}\times[n_k]
\]
dominates \(L_k\), since every vertex outside \(F_k\) has exactly one
neighbor in \(F_k\). As \(|F_k|=n_k\) and \(|V(L_k)|=4n_k\), we have
\[
    \dom(L_k)\leq\frac14.
\]
Consequently,
\[
    \limsup_{k\to\infty}\dom(L_k)
    \leq\frac14
    <0.2636
    \leq\liminf_{k\to\infty}\dom(G_k).
\]
Thus the two deterministic graph sequences have the same local limit
\(T_3\), but their dominating-set densities remain separated. In
particular, interleaving the two sequences yields a locally convergent
sequence whose dominating-set densities do not converge.

\end{exam}

The following proposition gives a local optimization representation of the dominating-set density for both finite graphs and graphings.
Its continuity under local-global convergence will follow in Section \ref{sec:graphing-optimization} from the general value-convergence theorem.

\begin{prop}\label{prop:dominating}
	For every graphing \(\mathbf{G}=(V,E,\mu)\), it holds that
	\begin{equation*}
		\dom(\mathbf{G})=\inf_{a:V\to \{0,1\}}\int_{V}\bigg( a_v+(1-a_v)\prod_{u\sim v}(1-a_u) \bigg)\mu(\md v),
	\end{equation*}
	where the infimum is over measurable controls. In particular, for every finite graph \(G=(V,E)\),
	\[
		\dom(G) = \inf_{a\in\{0,1\}^{V}} \frac{1}{|V|} \sum_{v\in V} \bigg( a_v+(1-a_v)\prod_{u\sim v}(1-a_u) \bigg).
	\]
\end{prop}
As for the other two examples, the same identity remains valid if the range of the control is taken over \([0,1]\). The proof of Proposition~\ref{prop:dominating} is deferred to
Section~\ref{sec:proofs-examples}.

Propositions~\ref{prop:independence}, \ref{prop:maxcut}, and \ref{prop:dominating} share a common structure. In each case, one chooses a control profile on the graph and evaluates this profile
through a local functional depending on the value at a vertex and on the values
at its neighbors. The resulting objective is global, since it is obtained by
averaging these local quantities over all vertices.

\section{Graphing optimization}\label{sec:graphing-optimization}

We now introduce the graph optimization problem and its graphing counterpart.
We then impose assumptions under which the corresponding optimal values are stable under local-global convergence.
We also derive the associated first-order optimality conditions.

\subsection{Setup}
Let \((A,d_A)\) be an arbitrary metric space, called the individual control space.
For a graphing \(\mathbf G=(V,E,\mu)\), a control profile is a measurable map
\[
	a:V(\mathbf G)\to A,
\]
assigning a control in \(A\) to each vertex.
We denote the corresponding sets of feasible control profiles by
\[
	\mathcal A_{\mathbf G}:=\biggl\{a:V(\mathbf G)\to A:a\text{ is measurable and } \int_{V}d_{A}(a_{v},\bar{a})^{2}\mu(\md v)<\infty \text{ for some }\bar{a}\in A\biggr\}.
\]
We consider local cost functions that depend not only on the control assigned to a given vertex, but also on the control profile of its neighboring vertices.
Since the number of neighbors may vary from vertex to vertex and the neighbors are unordered, we represent a local cost by a family of symmetric functions indexed by the degree.

\begin{defn}\label{def:local-cost}
	A \emph{local cost function} is a family
	\[
		(f_d)_{d=0}^D,\qquad f_d:A\times A^d\to\mathbb R,
	\]
	such that, for every \(d\in\{0,\ldots,D\}\), the function \(f_d\) is symmetric in its last \(d\) variables.
	For a vertex \(v\) with neighbors \(u_1,\ldots,u_d\), the local cost associated with a control profile \(a\) is given by
	\[
		f_d(a_v,a_{u_1},\ldots,a_{u_d}).
	\]
\end{defn}
We next introduce a convenient representation of the neighboring control profile through finite counting measures.
For \(d\in\{0,\ldots,D\}\), let
\[
	\mathscr{D}_d(A):=\bigg\{\sum_{i=1}^d\delta_{a_i}:a_i\in A\bigg\},
\]
with the convention that \(\mathscr{D}_0(A)=\{0\}\).
We set
\[
	\mathscr{D}(A):=\coprod_{d=0}^D\mathscr{D}_d(A),
\]
equipped with the coproduct topology, where each \(\mathscr{D}_d(A)\) carries the weak topology.
Thus, \(\mathscr{D}(A)\) is the space of finite counting measures on \(A\) with total mass at most \(D\).
In particular, if \(A\) is compact, then \(\mathscr{D}(A)\) is also compact. For a control profile  \(a\in\mathcal A_{\mathbf G}\), we define the local aggregate at a vertex \(v\in V\) by
\[
	\xi_v[a]:=\sum_{u\sim v}\delta_{a_u}\in\mathscr{D}(A).
\]
Thus, \(\xi_v[a]\) records the multiset of controls chosen by the neighbors of \(v\), including multiplicities.
We use counting measures rather than normalized empirical measures in order to retain the degree information of the underlying neighborhood. By the symmetry of \(f_d\), the family in Definition~\ref{def:local-cost} induces a well-defined function
\[
	f:A\times\mathscr{D}(A)\to\mathbb R
\]
through the identity
\[
	f\bigg(a,\sum_{i=1}^d\delta_{b_i}\bigg):=f_d(a,b_1,\ldots,b_d).
\]
Conversely, every function \(f:A\times\mathscr{D}(A)\to\mathbb R\) determines a family of symmetric functions \((f_d)_{d=0}^D\) in this way.
We will therefore identify a local cost function with its representation on \(A\times\mathscr{D}(A)\) and write the local cost at a vertex \(v\) as
\[
	f(a_v,\xi_v[a]).
\]
Moreover, \(f\) is continuous on \(A\times\mathscr{D}(A)\) if and only if each \(f_d\) is continuous on \(A\times A^d\). For a graphing \(\mathbf G=(V,E,\mu)\), the associated global objective is obtained by averaging the local costs over all vertices with respect to \(\mu\) and is defined by
\[
	J_{\mathbf G}(a):=\int_V f(a_v,\xi_v[a])\,\mu(\md v),\qquad a\in\mathcal A_{\mathbf G}.
\]
The corresponding graphing optimization problem is
\[
	\mathbb V(\mathbf G):=\inf_{a\in\mathcal A_{\mathbf G}}J_{\mathbf G}(a).
\]
For a finite graph \(G=(V,E)\), we always interpret it as a graphing equipped with uniform probability measure on \(V\) and define \(\mathcal{A}_{G}, J_{G}, \mathbb{V}(G)\) accordingly.

\begin{rmk}
	We stress the distinction between a  graphing game and a  graphing optimization problem.
	In a graphing game, each agent faces an individual objective that depends only on the controls in its neighborhood.
	By contrast, in a graphing optimization problem, one considers a global objective for the entire system obtained by averaging the local contributions over all vertices.
	The optimization therefore depends on how a control profile is distributed across the graphing and cannot in general be determined from the uncolored local structure alone.
	As we will see below, this is precisely why local convergence of the underlying graphs is in general insufficient and the stronger notion of local-global convergence is required.
\end{rmk}

\subsection{Value convergence}
We now state the convergence result of the optimal values under local-global convergence.
\begin{asmp}\label{asmp-af}
	Assume that:
	\begin{enumerate}[(i)]
		\item \((A,d_A)\) is a compact metric space;
		\item the local cost function $f:A\times \mathscr D(A)\to\mathbb R$ is continuous.
	\end{enumerate}
\end{asmp}

\begin{thm}\label{thm:value-conv}
	Let \((G_n)_{n\geq 1}\) be a sequence of finite graphs, and suppose that \(G_n\) converges locally-globally to a graphing \(\mathbf G\). Under Assumption~\ref{asmp-af}, we have
	\[
		\lim_{n\to\infty}\mathbb V(G_n)=\mathbb V(\mathbf G).
	\]
\end{thm}

The proof of Theorem~\ref{thm:value-conv} is deferred to Section~\ref{sec:proofs-graphing-optimization}.

\begin{rmk}
	The compactness assumption on \(A\) is used to approximate arbitrary control profiles by finite-valued profiles. This is the step where local-global convergence enters: after quantizing \(A\) by a finite net, the resulting control profile can be viewed as a finite coloring.
	One can relax the compactness assumption on \(A\) by imposing a coercivity condition on the local cost.
	For example, suppose that
	\[
		f_{d}(a_{0},a_{1},\dots,a_{d})=l(a_{0})+h_{d}(a_{0},a_{1},\dots,a_{d})
	\]
	where \(l\) is continuous  with compact sublevel sets and  \((h_{d})_{d=0}^{D}\) is continuous and  uniformly bounded.
	Then we can show the convergence of the graphing optimization problem by a standard truncation argument.
\end{rmk}

\begin{rmk}
	The local cost \(f\) depends on the control profile at a vertex and its immediate neighbors.
	For any fixed radius \(r\), the same conclusion  holds  for bounded continuous local costs $F$ on \(A\)-marked rooted \(r\)-balls with  objective
	\[
	J_{\mathbf G}(a)
	=
	\int_V F\bigl(B_r(\mathbf G,v,a)\bigr)\,\mu(\md v),
    \]
\end{rmk}

The following corollary follows from the same argument as the proof of Theorem \ref{thm:value-conv}.
\begin{cor}
	Under Assumption \ref{asmp-af}, if two graphings \(\mathbf{G}_{1},\mathbf{G}_{2}\) are locally-globally equivalent in the sense that
	\[
		\mathcal{Q}_{r,C}(\mathbf{G}_{1})=\mathcal{Q}_{r,C}(\mathbf{G}_{2}) \quad \text{ for any } r\in \mathbb{Z}_{+} \text{ and finite color set } C,
	\]
	then \(\mathbb{V}(\mathbf{G}_{1})=\mathbb{V}(\mathbf{G}_{2})\).
\end{cor}

Theorem~\ref{thm:value-conv} provides a general criterion for proving
convergence of graph parameters under local-global convergence. Suppose that
a graph parameter \(P(G)\) on finite graphs and its graphing analogue
\(P(\mathbf G)\) admit a representation of the following form:
\begin{enumerate}[(i)]
	\item there are a compact metric space \(A\) and a continuous local
	      cost function \(f:A\times\mathscr D(A)\to\mathbb R\);
	\item for every finite graph \(G=(V,E)\),
	      \(
	      P(G)=\inf_{a\in \mathcal A_G}J_G(a);
	      \)
	\item for every graphing \(\mathbf G=(V,E,\mu)\),
	      \(
	      P(\mathbf G)=\inf_{a\in\mathcal A_{\mathbf G}}J_{\mathbf G}(a).
	      \)
\end{enumerate}
Then, if \(G_n\to\mathbf G\) locally-globally, Theorem~\ref{thm:value-conv}
implies
\[
	\lim_{n\to\infty}P(G_n)=P(\mathbf G).
\]
The same statement holds for the corresponding supremum formulation.
In particular, Propositions~\ref{prop:independence}, \ref{prop:maxcut}, and \ref{prop:dominating} thereby establish the stability of the independence density, maximum-cut density, and dominating-set density under local-global convergence.

\subsection{First-order optimality conditions}

We now discuss first-order optimality conditions for graphing optimization problems. For this purpose, we impose additional Hilbert space structure on the control space.
That is, we assume the control set \(A\) to be a closed convex subset of a Hilbert space. 

We need the following notation. For every \(d\in\{0,\dots, D\}\), let
\[
	z=\sum_{i=1}^d\delta_{a_i}\in\mathscr D_d(A).
\]
By definition of the symmetric representatives, \(f(a_{0},z)=f_d(a_{0},a_1,\dots,a_d)\).
Since \(H\) is a Hilbert space, we identify the Gâteaux derivative of \(f_d\)
with its Riesz representative and write
\[
	\D f_d(a_{0},a_1,\dots,a_d) = \partial_a f_d(a_{0},a_1,\dots,a_d) \oplus (\D_{\xi} f_d)_1(a_{0},a_1,\dots,a_d) \oplus\cdots\oplus (\D_{\xi} f_d)_d(a_{0},a_1,\dots,a_d).
\]
Here \(\partial_a f_d\) denotes the derivative with respect to the root
coordinate, while \((\D_{\xi} f_d)_i\) denotes the derivative with respect to the
\(i\)-th neighbor coordinate. In particular, if
\[
	\xi_{v}[a]=\sum_{u\sim v}\delta_{a_u},
\]
we write \(\partial_a f(a_v,\xi_{v}[a])\) for the derivative with respect to the root
control \(a_v\). Moreover, for \(u\sim v\), we write
\((\D_{\xi} f)_u(a_v,\xi_{v}[a])\) for the derivative with respect to the neighbor
coordinate corresponding to \(u\). This notation is understood through the
symmetric representative associated with the unordered family \((a_u)_{u\sim v}\).

\begin{asmp}\label{asmp-fo}
	We assume that:
	\begin{enumerate}[(i)]
		\item \(H\) is a separable Hilbert space and \(A\subseteq H\) is nonempty, closed, and convex;
		\item  for every \(d\in\{0,\dots, D\}\), the symmetric representative \(f_{d}\) admits a Gâteaux differentiable extension to an open neighborhood of \(A^{d+1}\) in \(H^{d+1}\);
		\item the derivatives \(\partial_{a} f\) and \(\D_{\xi}f\) have linear growth, i.e., for the symmetric representatives \(\|\D f_{d}(a_{0},a_{1},\dots, a_{d})\|\leq  C(1 + \|a_{0}\| + \sum_{i=1}^{d}\|a_{i}\|)\), where $(a_0,\dots,a_d)\in A^{d+1}$.
	\end{enumerate}
\end{asmp}

\begin{prop}
	\label{prop:first-variation-static}
	Under Assumption~\ref{asmp-fo}, let \(a,b\in\mathcal A_{\mathbf G}\). Then the first variation of \(J_{\mathbf G}\) at \(a\) in the admissible
	direction \(b-a\) is given by
	\[
		\delta J_{\mathbf G}(a)[b-a] =\int_V\bigg[\left\langle\partial_a f(a_v,\xi_{v}[a]),b_v-a_v\right\rangle+\sum_{u\sim v}\left\langle(\D_{\xi} f)_u(a_v,\xi_{v}[a]),b_u-a_u\right\rangle\bigg]\mu(\md v).
	\]
	Moreover, if \(a^*\) is an optimizer of \(\mathbb V(\mathbf G)\), then for \(\mu\)-a.e. \(v\)
	\[
		\bigg\langle \partial_a f(a_v^*,\xi_{v}[a^*]) + \sum_{u\sim v} (\D_{\xi} f)_v(a_u^*,\xi_{u}[a^*]), \bar{a}-a_v^* \bigg\rangle  \geq 0  \text{ for any }\bar{a}\in  A.
	\]
	If \(a^\ast_{v} \in \operatorname{int}(A)\) for \(\mu\)-a.e. \(v\), this reduces to
	\[
		\partial_a f(a_v^*,\xi_{v}[a^*]) + \sum_{u\sim v} (\D_{\xi} f)_v(a_u^*,\xi_{u}[a^*])=0, \quad \mu\text{-a.e.}
	\]

\end{prop}
The proof of Proposition~\ref{prop:first-variation-static} is deferred to
Section~\ref{sec:proofs-graphing-optimization}.

\section{Decentralized graphing control}\label{sec-graph-control}

In this section, we extend the static graphing optimization problem to a dynamic stochastic control setting.
The state dynamics are decentralized across vertices, while interactions between neighboring vertices enter through the running and terminal costs.
We first introduce the stochastic control problem on a graphing and its finite-graph counterpart.
We then establish the convergence of the corresponding optimal values under local-global convergence and derive a stochastic maximum principle for the limiting graphing control problem.

\subsection{Setup}

Let \(\mathbf G=(V,E,\mu)\) be a graphing with degrees bounded by \(D\).
We construct an auxiliary graphing \(\mathbf{G}'=(V,E',\mu)\), in which two distinct vertices are adjacent whenever their graph distance in \(\mathbf G\) is at most two.
Since \(\mathbf G'\) has degrees bounded by \(D^2\), by \cite[Proposition 4.6]{kechris99borel} there exists a Borel measurable coloring
\[
	c:V\to\{1,\ldots,D^2+1\}
\]
such that
\begin{equation}\label{eqn-color}
	c(u)\neq c(v)\qquad\text{whenever }d_{\mathbf G}(u,v)\in\{1,2\}.
\end{equation}
In particular, for every \(v\in V\), all vertices in \(\{v\}\cup N_{\mathbf{G}}(v)\) have distinct colors. Let \((\Omega,\mathcal F,\P)\) be a probability space carrying independent random pairs
\[
	(\zeta_i,B_i),\qquad i=1,\ldots,D^2+1,
\]
where \(B_1,\ldots,B_{D^2+1}\) are independent standard Brownian motions and \(\zeta_1,\ldots,\zeta_{D^2+1}\) are independent random variables with common distribution \(\rho\in\mathscr P_2(\mathbb R)\), independent of the Brownian motions.
For each \(v\in V\), we define measurable maps \(x:V\times\Omega \to \mathbb{R}\) and  \(W:V\times \Omega\times [0,T]\to \mathbb{R}\) by
\[
	x_v:=\zeta_{c(v)},\qquad W_v:=B_{c(v)}.
\]
It follows from \eqref{eqn-color} that, for every \(v\in V\), the random pairs
\[
	(x_u,W_u)_{u\in\{v\}\cup N_{\mathbf{G}}(v)}
\]
are jointly independent and identically distributed. Let \(\mathbf{F}=(\mathcal{F}_{t})_{0\leq t\leq T}\) be the usual augmentation of the filtration
\begin{equation*}
	\sigma\bigl(\zeta_{i},B_{i}(s):1\leq i\leq D^{2}+1, 0\leq s\leq t\bigr).
\end{equation*}
For each \(v\in V\), the local filtration \(\mathbf F^v=(\mathcal F_t^v)_{0\leq t\leq T}\) is the augmented filtration generated by the initial state \(x_v\) and the driving noise \(W_v\). Let \(A \subseteq \mathbb{R}\) be the individual control space.
A \emph{decentralized control} is a jointly measurable map
\[
	\alpha:V\times\Omega\times[0,T]\to A
\]
such that, for every \(v\in V\), the process \(\alpha_v\) is \(\mathbf F^v\)-progressively measurable.
We denote the set of admissible decentralized controls by
\[
	\mathcal A_{\mathbf G}([0,T]):=\left\{\alpha:\alpha\text{ is a decentralized control and }\int_V\E\biggl[\int_0^T |\alpha_v(t)|^2\md t\biggr]\mu(\md v)<\infty\right\}.
\]
When \(A\) is compact, the integrability condition above is automatically satisfied. For \(\alpha\in\mathcal A_{\mathbf G}([0,T])\), the state process at \(v\in V\) is defined by
\begin{equation}\label{eqn-sde}
	X_v(t)=x_v+\int_0^t b(X_v(s),\alpha_v(s))\md s+\int_0^t\sigma(X_v(s),\alpha_v(s))\md W_v(s).
\end{equation}
Thus, the state dynamics are decentralized in the sense that the evolution of \(X_v\) depends only on the state and control at \(v\).
The graph interaction will instead enter through the objective functional. We use the local aggregate notation introduced in Section~\ref{sec:graphing-optimization} also for states.
For a state profile \(X\), we define
\[
	\xi_v[X](t):=\sum_{u\sim v}\delta_{X_u(t)}\in \mathscr{D}(\mathbb R).
\]
Thus, \(\xi_v[X](t)\) records the states of the neighbors of \(v\) at time \(t\). We consider a running cost
\[
	f:\mathbb R\times A\times \mathscr{D}(\mathbb R)\to\mathbb R
\]
and a terminal cost
\[
	g:\mathbb R\times \mathscr{D}(\mathbb R)\to\mathbb R.
\]
For \(\alpha\in\mathcal A_{\mathbf G}([0,T])\), we define the global objective
\[
	J_{\mathbf G}(\alpha):=\int_V\E\left[\int_0^T f\bigl(X_v(t),\alpha_v(t),\xi_v[X](t)\bigr)\md t+g\bigl(X_v(T),\xi_v[X](T)\bigr)\right]\mu(\md v).
\]
The decentralized graphing control problem is then defined by
\[
	\mathbb V(\mathbf G):=\inf_{\alpha\in\mathcal A_{\mathbf G}([0,T])}J_{\mathbf G}(\alpha).
\]
The corresponding control problem on a finite graph \(G=(V,E)\) with degrees bounded by \(D\) is defined analogously.
We choose a proper coloring of \(G\) with colors in \(\{1,\ldots,D^2+1\}\), such that \eqref{eqn-color} holds, and let \(\mathcal A_G([0,T])\) denote the corresponding family of decentralized controls.
For \(\alpha\in\mathcal A_G([0,T])\), we set
\[
	J_G(\alpha):=\frac{1}{|V|}\sum_{v\in V}\E\left[\int_0^T f\bigl(X_v(t),\alpha_v(t),\xi_v[X](t)\bigr)\md t+g\bigl(X_v(T),\xi_v[X](T)\bigr)\right],
\]
and define
\[
	\mathbb V(G):=\inf_{\alpha\in\mathcal A_G([0,T])}J_G(\alpha).
\]
This is a decentralized stochastic control problem whose objective depends only on the joint law of the state-control variables within \(\{v\}\cup N_{\mathbf G}(v)\), and \eqref{eqn-color} ensures that these variables are driven by mutually independent and identically distributed initial states and Brownian motions.
Moreover, the control problem does not depend on the particular choice of coloring \(c\), provided that \eqref{eqn-color} holds.

One may wish to allow the state dynamics themselves to involve graph interactions.
However, a jointly measurable graphing realization with independent local noise at every vertex cannot in general be constructed, which motivates the decentralized state dynamics considered here.
This is fundamentally different from the graphon setting.
In the dense regime, a law of large numbers effect averages the randomness across neighborhoods, so the limiting dynamics can essentially be described through marginal distributions and a single representative Brownian motion.

By contrast, in the graphing setting each node interacts with only finitely many neighbors, even in the limit.
Defining graph-interacting state dynamics would therefore require a jointly measurable specification of the full joint law of the states and driving noises over the connected component, in particular of
\[
	(W_{u})_{u\in C_{\mathbf G}(v)}.
\]
Pairwise independence alone is not sufficient for this purpose, and the graphing limit does not in general provide a jointly measurable realization of such componentwise independent randomness.
For this reason, we restrict graph interaction to the cost functional and retain decentralized state dynamics.
The following proposition makes this obstruction concrete.
In its proof, the almost-sure limit is first observed to be measurable with respect to the tail \(\sigma\)-algebra of the independent sequence, after which Kolmogorov's 0-1 law implies that the limit is almost surely constant.

\begin{prop}
	Let \(\mu\) be the uniform probability measure on \(\mathbb{T}=\mathbb{R}/\mathbb{Z}\) and \(\theta\) be an irrational number.
	Set \(T(v)=v+\theta \mod 1\) and \(E= \{(v,Tv),(v,T^{-1}v):v\in \mathbb{T}\}\).
	We consider a graphing \(\mathbf{G}=(\mathbb{T}, E, \mu)\).
	Then, there is no jointly measurable
	\[
		X:\mathbb{T}\times\Omega\to\mathbb{R}
	\]
	such that, for every \(v\in V\), the collection \((X_u)_{u\in C_{\mathbf{G}}(v)}\) is jointly independent and each random variable has a non-atomic distribution.
\end{prop}
\begin{proof}
	We prove the statement by contradiction.
	Assume that \(X\) is a jointly measurable map such that on each connected component \((X_u)_{u\in C_{\mathbf{G}}(v)}\) are jointly independent and with non-atomic distributions.

	Since \(\theta\) is irrational, there exists a sequence \((n_{k})_{k\geq 1}\) such that \(T^{(n_{k})}(v)\to v\) for \(\mu\)-a.e. \(v\).
	Since \(\mu\) is translation invariant, translations are strongly continuous on \(L^{0}(\mu\otimes \P)\).
	Therefore, by the joint measurability of \(X\) and \(n_{k}\theta\to 0 \mod 1\), we have \(X(T^{(n_{k})}(v),\omega)\) converges to \(X(v,\omega)\) in measure \(\mu\otimes \P\).
	By passing to a subsequence, we may assume  \(X(T^{(n_{k})}(v),\omega)\) converges to \(X(v,\cdot)\)  \(\P\)-a.s. for almost every \(v\).
	Fix such a \(v_{0}\).
	Then by assumption, the random variables \(X(T^{(n_{1})}(v_{0}),\cdot)\), \(X(T^{(n_{2})}(v_{0}),\cdot)\), \dots are jointly independent.
	By Kolmogorov's 0-1 law, their almost sure limit \(X(v_{0},\cdot)\) is  almost surely constant,  contradicting the non-atomic assumption.
\end{proof}

\subsection{Value convergence}
As in the graphing optimization problem, the values of decentralized graphing control problems converge to the limiting problem if the underlying graphs converge under the local-global topology.

\begin{asmp}
	\label{asmp-control-conv}
	We assume that:
	\begin{enumerate}[(i)]
		\item \(A\) is compact;
		\item \(b,\sigma\) are bounded and uniformly Lipschitz;
		\item for every \(d\in\{0,\ldots,D\}\), the symmetric representatives \(f_d\) and \(g_d\) are bounded and uniformly Lipschitz.
	\end{enumerate}
\end{asmp}

\begin{thm}
	\label{thm-control-conv}
	Let \((G_n)_{n\geq 1}\) be a sequence of finite graphs, and suppose that \(G_n\) converges locally-globally to a graphing \(\mathbf G\).
	Under Assumption~\ref{asmp-control-conv}, we have
	\[
		\lim_{n\to\infty}\mathbb V(G_n)=\mathbb V(\mathbf G).
	\]
\end{thm}

Theorem~\ref{thm-control-conv} provides a limiting formulation of decentralized stochastic control on uniformly bounded-degree networks.
Its contribution can be understood in relation to the approximation results of \citet{JacksonLacker2025Distributed}, who derive non-asymptotic estimates for the gap between the values of full-information and decentralized control problems under convexity and regularity assumptions.
In the mean-field regime, these estimates yield  convergence of values of both full-information and decentralized problems to the value of a  mean-field control problem.
For normalized interactions on \(d_n\)-regular graphs, their information-gap bound is of order \(O(\frac{1}{d_{n}})\), under the corresponding assumptions on the costs and initial law.
Thus, when the degrees diverge as the network expands, the cost of restricting information vanishes, allowing the full-information and distributed problems to share a common limit.

The uniformly bounded-degree regime considered here is fundamentally different.
In this case, the preceding estimate does not tend to zero and therefore does not identify the decentralized value with the full-information value asymptotically.
Indeed, the information constraint can have a persistent effect, and the two problems can converge to different limiting values.
The nonvanishing upper bound alone does not establish such a separation, but it shows why the comparison with full information cannot by itself resolve the sparse convergence problem.
For general local objectives, neither the existence nor the identification of a limiting decentralized value follows from this comparison.

Our framework addresses this sparse convergence problem directly, by identifying the graphing control problem as the limit of the finite decentralized problems.
The key point is that, even though each control uses only private information and each cost involves only a finite neighborhood, the planner optimizes the arrangement of control laws across the entire network.
Local weak convergence does not in general retain the information needed for this optimization, as illustrated by the graph optimization examples in Section~\ref{sec:examples}.
Local-global convergence preserves the distributions of colored neighborhoods and hence the spatial arrangements arising from finite approximations of the admissible control laws.
This allows us to establish value convergence without convexity of the objective or a vanishing gap to the full-information problem, while retaining the sparse interaction structure in the limiting graphing.

\subsection{Stochastic maximum principle}

We now derive first-order optimality conditions for the decentralized graphing control problem.
Throughout this subsection, we identify the local cost functions with their symmetric representatives introduced above.
We define the Hamiltonian
\[
	H:\mathbb R\times A\times\mathscr{D}(\mathbb R)\times\mathbb R\times\mathbb R\to\mathbb R
\]
by
\[
	H(x,a,\xi,y,z):=b(x,a)y+\sigma(x,a)z+f(x,a,\xi).
\]
For an admissible control \(\alpha\) and its associated state \(X\), we write
\[
	\theta_v(t):=\bigl(X_v(t),\alpha_v(t),\xi_v[X](t)\bigr).
\]

\begin{asmp}\label{asmp-control}
	We assume that:
	\begin{enumerate}[(i)]
		\item the initial state \(x:V\times \Omega\to \mathbb{R}\) is square-integrable,
		      \(
		      \int_{V} \E\bigl[|x_{v}|^{2}\bigr]\mu(\md v)<\infty;
		      \)
		\item \(A\subseteq\mathbb{R} \) is nonempty, closed, and convex;
		\item \(b,\sigma:\mathbb R\times A\to\mathbb R\) are continuously differentiable and have bounded first derivatives;
		\item for every \(d\in\{0,\ldots,D\}\), the symmetric representatives \(f_d\) and \(g_d\) are continuously differentiable and have bounded first derivatives.
	\end{enumerate}
\end{asmp}
We introduce the spaces 
\[
	\mathbb{S}_{\mathbf G}^2:=\left\{Y:V\times \Omega \times [0,T]\to \mathbb{R}:\int_V\E\left[\sup_{0\leq t\leq T}|Y_v(t)|^2\right]\mu(\md v)<\infty\right\}
\]
and
\[
	\mathbb{H}_{\mathbf G}^2:=\left\{Z: V\times \Omega \times [0,T]\to \mathbb{R}:\int_V\E\left[\int_0^T|Z_v(t)|^2\md t\right]\mu(\md v)<\infty\right\}.
\]
In \(\mathbb{S}^{2}_{\mathbf{G}}\), the processes are jointly measurable and, for \(\mu\)-a.e. \(v\),  continuous and \(\mathbf{F}\)-adapted.
In \(\smash{\mathbb{H}^{2}_{\mathbf{G}}}\), they are jointly measurable and  \(\mathbf{F}\)-predictable.
We further denote by \(\mathbb{M}_{\mathbf G}^{2,\perp}\) the collection of jointly measurable families \(N=(N_v)_{v\in V}\) such that, for \(\mu\)-a.e.\ \(v\), \(N_v\) is a square-integrable \(\mathbf F\)-martingale with \(N_v(0)=0\), strongly orthogonal to \(W_v\), and
\[
	\int_V\E\bigl[[N_v]_T\bigr]\mu(\md v)<\infty.
\]
For a given admissible pair \((X,\alpha)\), the adjoint process is the graphing BSDE
\begin{equation}\label{eqn-bsde}
	\left\{\begin{aligned}
		\md Y_v(t) & =-\biggl[\partial_xH(\theta_v(t),Y_v(t),Z_v(t))+\sum_{u\sim v}(\D_\xi f)_v(\theta_u(t))\biggr]\md t+Z_v(t)\md W_v(t)+\md N_v(t), \\
		Y_v(T)     & =\partial_x g(X_v(T),\xi_v[X](T))+\sum_{u\sim v}(\D_\xi g)_v(X_u(T),\xi_u[X](T)),
	\end{aligned}\right.
\end{equation}
Since \(b\) and \(\sigma\) depend only on the state and control at the local vertex, we have \(\D_\xi H=\D_\xi f\).
In particular, the neighboring terms in \eqref{eqn-bsde} depend on the neighboring admissible pair but not on the neighboring adjoint processes.

\begin{prop}\label{prop-bsde-wellposed}
	Under Assumption~\ref{asmp-control}, for every admissible pair \((X,\alpha)\), the adjoint equation \eqref{eqn-bsde} admits a unique solution
	\[
		(Y,Z,N)\in \mathbb{S}_{\mathbf G}^2\times \mathbb{H}_{\mathbf G}^2\times \mathbb{M}_{\mathbf G}^{2,\perp}.
	\]
\end{prop}
Given the adjoint processes \((Y,Z,N)\), we establish the first variation of \(J_{\mathbf{G}}\).
\begin{lem}
	\label{lem-gateaux}
	Let \(\alpha,\beta\in \mathcal{A}_{\mathbf{G}}([0,T])\) and \(h=\beta-\alpha\).
	Let \((Y,Z,N)\) be the adjoint process associated with \(\alpha\).
	Under Assumption \ref{asmp-control}, the G\^ateaux derivative of \(J_{\mathbf{G}}\) at \(\alpha\) in the direction \(h\) exists and is given by
	\begin{equation*}
		\delta J_{\mathbf{G}}(\alpha)[h]= \int_{V} \E\biggl[\int_{0}^{T}\partial_{a}H(\theta_{v}(t),Y_{v}(t),Z_{v}(t))\cdot h_{v}(t)\md t \biggr]\mu(\md v).
	\end{equation*}
\end{lem}
Our main result is the following stochastic maximum principle for the decentralized graphing control problem.
\begin{thm}[Maximum principle]
	\label{thm-necessary-mp}
	Suppose that Assumption~\ref{asmp-control} holds.
	Let \(\alpha^{*}\in \mathcal{A}_{\mathbf{G}}([0,T])\) be an optimal control, \(X^{*}\) be the associated state process, and \((Y^{*},Z^{*},N^{*})\) be the corresponding adjoint process solving \eqref{eqn-bsde}.
	Then, for every \(a\in A\),
	\begin{equation}
		\label{eqn-mp-ineq}
		\E\Bigl[\partial_{a}H(\theta_{v}^{*}(t),Y_{v}^{*}(t),Z_{v}^{*}(t))\Big| \mathcal{F}^{v}_{t}\Bigr]\cdot\bigl(a-\alpha_{v}^{*}(t)\bigr)\geq 0
	\end{equation}
	holds \(\md t\otimes \mu(\md v)\otimes \P\)-a.s., where \(\theta^{*}=(X^{*},\alpha^{*},\xi[X^{*}])\).
	In particular, if \(\alpha_{v}^{*}(t)\in \operatorname{int}(A)\), then
	\begin{equation*}
		\E\Bigl[\partial_{a}H(\theta_{v}^{*}(t),Y_{v}^{*}(t),Z_{v}^{*}(t))\Big |\mathcal{F}^{v}_{t} \Bigr]=0.
	\end{equation*}
\end{thm}

We finally give a sufficient optimality condition.
Since the local aggregate is an unordered counting measure, convexity is understood through the symmetric representatives.
\begin{asmp}
	\label{asmp-control-convex}
	In addition to Assumption~\ref{asmp-control}, assume that:
	\begin{enumerate}[(i)]
		\item for every \(d\in\{0,\ldots,D\}\), \(g_d\) is convex in all its arguments;
		\item for every \(d\in\{0,\ldots,D\}\) and for \(\md t\otimes\mu(\md v)\otimes\P\)-a.e.\ \((t,v,\omega)\), the function
		      \[
			      (x,a,(x_i)_{i=1}^d)\longmapsto H_d(x,a,(x_i)_{i=1}^d,Y^{*}_{v}(t),Z^{*}_{v}(t)) \text{ is convex,}
		      \]
		      where \((H_{d})_{d=0}^{D}\) are the symmetric representatives of \(H\).
	\end{enumerate}
\end{asmp}

\begin{thm}[Sufficient maximum principle]\label{thm-sufficient-mp}
	Suppose that Assumptions~\ref{asmp-control} and \ref{asmp-control-convex} hold.
	Let \(\alpha^*\in\mathcal A_{\mathbf G}([0,T])\), let \(X^*\) be the associated state, and let \((Y^*,Z^*,N^*)\) be the corresponding adjoint process.
	Assume that
	\begin{equation}\label{eqn-pointwise-min}
		\E\bigl[H(X_v^*(t),\alpha^{*}_{v}(t),\xi_v[X^{*}](t),Y_v^*(t),Z_v^*(t))|\mathcal F_t^v\bigr]=\inf_{a\in A}\E\bigl[H(X_v^*(t),a,\xi_v[X^{*}](t),Y_v^*(t),Z_v^*(t))|\mathcal F_t^v\bigr]
	\end{equation}
	for \(\md t\otimes\mu(\md v)\otimes\P\)-a.e.\ \((t,v,\omega)\).
	Then \(\alpha^*\) is an optimal control.
\end{thm}

\section{Proofs of Section~\ref{sec:examples}}\label{sec:proofs-examples}

\begin{proof}[Proof of Proposition~\ref{prop:independence}]
	For a graphing \(\mathbf{G}=(V,E,\mu)\) and \(a:V\to\{0,1\}\), we write
	\[
		J_{\mathbf{G}}(a):= \int_{V}  (1-a_v)\prod_{u\sim v}a_u \mu(\md v).
	\]
	Let \(H\subseteq V\) be a measurable independent set, and define
	\(a^H:V\to\{0,1\}\) by \(a_v^H:=\1_{\{v\notin H\}}\).
	Since \(H\) is independent, we have
	\[
		(1-a_v^H)\prod_{u\sim v}a_u^H=\1_H(v), \qquad\text{for every }v\in V.
	\]
	This yields \(J_{\mathbf{G}}(a^H)=\int_{V}\1_{H}(v) \mu(\md v)= \mu(H)\), and hence
	\[
		\alpha(\mathbf{G})=\sup_{H \text{ independent}} \mu(H)=\sup_{H \text{ independent}}J_{\mathbf{G}}(a^{H})\leq \sup_{a:V\to \{0,1\}}J_{\mathbf{G}}(a).
	\]
	Conversely, let \(a:V\to \{0,1\}\) be measurable, and define
	\[
		H^a:=\{v\in V: a_v=0 \text{ and } a_u=1 \text{ for every } u\sim v\}.
	\]
	Then \(H^a\) is a measurable independent set.
	Indeed, if \(v\in H^a\), then every neighbor \(u\sim v\) satisfies \(a_u=1\), and hence no neighbor of \(v\) belongs to
	\(H^a\). Moreover,
	\[
		\1_{H^a}(v)=(1-a_v)\prod_{u\sim v}a_u .
	\]
	Therefore, \(J_{\mathbf{G}}(a)=\mu(H^{a})\leq \alpha(\mathbf{G})\).
	Taking the supremum over	\(a:V\to \{0,1\}\) gives the reverse inequality and completes the proof.
\end{proof}

\begin{proof}[Proof of Proposition~\ref{prop:maxcut}]
	For a graphing \(\mathbf{G}=(V,E,\mu)\) and \(a:V\to\{0,1\}\), we write
	\[
		J_{\mathbf{G}}(a) := \frac{1}{2}\int_{V} \sum_{u\sim v} \bigl[a_u(1-a_v)+a_v(1-a_u)\bigr]\mu(\md v).
	\]
	Let \(H\subseteq V\) be a measurable cut set, and define
	\(a^H:V\to \{0,1\}\) by \(a_v^H:=\1_H(v)\). Then, for every edge \((u,v)\in E\),
	\[
		a_u^H(1-a_v^H)+a_v^H(1-a_u^H) = |\1_{H}(u)-\1_{H}(v)|.
	\]
	Hence,	\[
		\mc(\mathbf{G})= \sup_{H\subseteq V} \frac{1}{2}\int_{V}\sum_{u\sim v}|\1_{H}(u)-\1_{H}(v)|\mu(\md v) =\sup_{H\subseteq V} J_{\mathbf{G}}(a^{H})\leq \sup_{a:V\to \{0,1\}}J_{\mathbf{G}}(a).
	\]
	Conversely, let \(a:V\to\{0,1\}\), and set \(H^a:=\{v\in V:a_v=1\}\). Then
	\(a_u(1-a_v)+a_v(1-a_u)=1\) exactly when the edge \((u,v)\) crosses the cut
	\((H^a,(H^a)^c)\), and is zero otherwise.
	Thus,
	\(J_{\mathbf{G}}(a)\) is the cut value corresponding to the cut set \(H^{a}\).
	Taking the supremum over \(a:V\to \{0,1\}\) gives the reverse inequality and completes the proof.
\end{proof}

\begin{proof}[Proof of Proposition~\ref{prop:dominating}]
	For a graphing \(\mathbf{G}=(V,E,\mu)\) and \(a:V\to\{0,1\}\), we write
	\[
		J_{\mathbf{G}}(a):= \int_{V} \left( a_v+(1-a_v)\prod_{u\sim v}(1-a_u) \right)\mu(\md v).
	\]
	Let \(S\subseteq V\) be measurable and  dominating \(\mu\)-a.e., and define \(a^S:V\to \{0,1\}\) by \(a_v^S:=\1_S(v)\).
	Since \(S\) is dominating, for \(\mu\)-a.e. \(v\) either \(a_v^S=1\) or \(a_u^S=1\) for some \(u\sim v\).
	Hence, we have
	\[
		(1-a_v^S)\prod_{u\sim v}(1-a_u^S)=0 \qquad \text{for } \mu\text{-a.e. } v.
	\]
	This yields \(J_{\mathbf{G}}(a^S)=\int_{V}a^{S}_{v}\mu(\md v)=\mu(S)\), and
	\[
		\inf_{a: V\to\{0,1\}}J_{\mathbf{G}}(a)\leq \dom(\mathbf{G}).
	\]
	Conversely, let \(a: V\to \{0,1\}\) and define \(S^a:=\{v\in V:a_v=1\}\).
	Let
	\[
		U^a:=\{v\in V:a_v=0 \text{ and } a_u=0 \text{ for every }u\sim v\}
	\]
	be the set of vertices not dominated by \(S^a\). Then
	\[
		a_v+(1-a_v)\prod_{u\sim v}(1-a_u) = \1_{S^a}(v)+\1_{U^a}(v).
	\]
	Thus, \(J_{\mathbf{G}}(a)=\mu(S^{a})+\mu(U^{a})\).
	Since \(S^a\cap U^a=\varnothing\) and	\(S^a\cup U^a\) is a dominating set, we have
	\[
		J_{\mathbf{G}}(a) = \mu(S^{a}\cup U^{a}) \geq \dom(\mathbf{G}).
	\]
	Taking the infimum over \(a: V\to\{0,1\}\) gives the reverse inequality and
	completes the proof.
\end{proof}

\section{Proofs of Section~\ref{sec:graphing-optimization}}
\label{sec:proofs-graphing-optimization}

\begin{proof}[Proof of Theorem~\ref{thm:value-conv}]
	Fix \(\delta>0\). Since \(A\) is compact, there exists a finite set
	\(C\subseteq A\) such that
	\[
		A=\bigcup_{x\in C}B_\delta(x).
	\]
	In particular, there exists a measurable map \(\phi:A\to C\) such that
	\(d_A(x,\phi(x))<\delta\) for all \(x\in A\).
	By uniform continuity of \(f\) on the compact set \(A\times \mathscr{D}_{d}(A)\), there exists a modulus of continuity
	\(\omega_f\) such that, for every graph or graphing control profile \(a\),
	\[
		\bigl|J(\phi\circ a)-J(a)\bigr| \leq \omega_f(\delta):= \max_{0\leq d\leq D}\omega_{f_{d}}(\delta),
	\]
	where \(J\) denotes either \(J_G\) or \(J_{\mathbf G}\) and \(\omega_{f_{d}}\) denotes the modulus of continuity for \(f_{d}\).

	We first prove the upper bound. Let \(a\in\mathcal A_{\mathbf G}\) be a
	\(\delta\)-optimizer of \(\mathbb V(\mathbf G)\), and set \(c:=\phi\circ a\).
	Then \(c:V\to C\) is a finite coloring of the graphing \(\mathbf G\). By
	local-global convergence, there exists a sequence of colorings
	\(c_n:V(G_n)\to C\) such that under total variation distance on \(\mathscr{P}(\mathcal{U}_{1,C})\)
	\[
		\mathcal E_{1,c_{n}}(G_n)\to \mathcal E_{1,c}(\mathbf G).
	\]
	Define \(F:\mathcal U_{1,C}\to\mathbb R\) by
	\[
		F([G,v,c]):=f(c_v,\xi_{v}[c]).
	\]
	Then, we can write
	\[
		J_{G_n}(c_n)=\langle F,\mathcal E_{1,c_{n}}(G_n)\rangle, \qquad J_{\mathbf G}(c)=\langle F,\mathcal E_{1,c}(\mathbf G)\rangle.
	\]
	By the continuity of \(f\) and the compactness of \(A\), we have
	\[
		\lim_{n\to\infty}J_{G_n}(c_n) = J_{\mathbf G}(c).
	\]
	Moreover, by construction,
	\[
		J_{\mathbf G}(c) \leq J_{\mathbf G}(a)+\omega_f(\delta) \leq \mathbb V(\mathbf G)+\delta+\omega_f(\delta).
	\]
	Since \(\mathbb V(G_n)\leq J_{G_n}(c_n)\), it follows that
	\[
		\limsup_{n\to\infty}\mathbb V(G_n) \leq \mathbb V(\mathbf G)+\delta+\omega_f(\delta).
	\]
	Letting \(\delta\downarrow0\) gives
	\[
		\limsup_{n\to\infty}\mathbb V(G_n)\leq \mathbb V(\mathbf G).
	\]
	We now prove the lower bound.
	By passing to subsequence, we may assume that \(\lim_{n\to\infty}\mathbb{V}(G_{n})\) realize the \(\liminf\) of the original sequence.
	Let \(a_n\in\mathcal A_{G_n}\) be a
	\(\delta\)-optimizer of \(\mathbb V(G_n)\), and set \(c_n:=\phi\circ a_n\).
	By local-global convergence,  there
	exists a sequence of colorings \(\hat{c}_{n}:V\to C\) of \(\mathbf G\) such that
	\[
		\lim_{n\to\infty}d_{\mathrm{TV}}(\mathcal E_{1,c_{n}}(G_n), \mathcal E_{1,\hat{c}_{n}}(\mathbf G))=0.
	\]
	Similar to the argument in the upper bound, we obtain
	\[
		\lim_{n\to\infty}|J_{G_n}(c_n) -J_{\mathbf G}(\hat{c}_{n})| =0.
	\]
	Furthermore, from the construction of \(\phi\),
	\[
		|J_{G_n}(c_n)-J_{G_n}(a_n)| \leq \omega_f(\delta).
	\]
	Together with \(J_{\mathbf G}(\hat{c}_{n})\geq \mathbb V(\mathbf G)\) and
	\(J_{G_n}(a_n)\leq \mathbb V(G_n)+\delta\), we obtain
	\[
		\mathbb V(\mathbf G) \leq \liminf_{n\to\infty}J_{\mathbf{G}}(\hat{c}_n)= \liminf_{n\to\infty}J_{G_{n}}(c_{n}) \leq \liminf_{n\to\infty}\mathbb V(G_n)+\delta+\omega_f(\delta).
	\]
	Letting again \(\delta\downarrow0\), we conclude that
	\[
		\liminf_{n\to\infty}\mathbb V(G_n)\geq \mathbb V(\mathbf G).
	\]
	Combining the two bounds proves the claim.
\end{proof}

\begin{proof}[Proof of Proposition~\ref{prop:first-variation-static}]
	We fix \(v\in V\) and identify \(f(a_v,\xi_{v}[a])\) with its symmetric representative \(f_{\deg(v)}(a_v,(a_u)_{u\sim v})\), where the neighbor variables are viewed as a multiset.
	Let \(a,b\in\mathcal A_{\mathbf G}\).
	Since \(A\) is convex, the interpolation
	\[
		a^\varepsilon:=a+\varepsilon(b-a)
	\]
	is admissible for every \(\varepsilon\in[0,1]\). By the definition of the
	coordinate derivatives,
	\[
		\lim_{\varepsilon\downarrow 0} \frac{ f(a^\varepsilon_v,\xi_{v}[a^\varepsilon]) - f(a_v,\xi_{v}[a]) }{\varepsilon} = \left\langle \partial_a f(a_v,\xi_{v}[a]),b_v-a_v\right\rangle + \sum_{u\sim v} \left\langle (\D_{\xi} f)_u(a_v,\xi_{v}[a]),b_u-a_u \right\rangle .
	\]
	By the linear growth of the derivative, we have
	\begin{align*}
		 & \quad \sup_{\varepsilon\in(0,1]}\frac{1}{\varepsilon}|f(a^{\varepsilon}_{v},\xi_{v}[a^{\varepsilon}])-f(a_{v},\xi_{v}[a])|            \\
		 & \leq C\Bigl(1+ \|a_{v}\|+\|b_{v}\|+\sum_{u\sim v}(\|a_{u}\|+\|b_{u}\|)\Bigr)\Bigl(\|b_{v}-a_{v}\|+\sum_{u\sim v}\|b_{u}-a_{u}\|\Bigr) \\
		 & \leq C\Bigl(1+ \|a_{v}\|^{2}+\|b_{v}\|^{2}+ \sum_{u\sim v}\bigl(\|a_{u}\|^{2}+\|b_{u}\|^{2}\bigr)\Bigr).
	\end{align*}
	Integrating over \(V\) and applying the mass-transport identity, we deduce that
	\begin{equation*}
		\int_{V}\sup_{\varepsilon\in(0,1]}\frac{1}{\varepsilon}|f(a^{\varepsilon}_{v},\xi_{v}[a^{\varepsilon}])-f(a_{v},\xi_{v}[a])|\mu(\md v)<\infty.
	\end{equation*}
	Hence, we may pass the limit through the integral in the definition of \(J_{\mathbf G}\).
	This gives
	\[
		\delta J_{\mathbf G}(a)[b-a] =  \int_V \left[ \left\langle \partial_a f(a_v,\xi_{v}[a]),b_v-a_v \right\rangle + \sum_{u\sim v} \left\langle (\D_{\xi} f)_u(a_v,\xi_{v}[a]),b_u-a_u \right\rangle \right]\mu(\md v).
	\]
	Now let \(a^*\) be an optimizer of \(\mathbb V(\mathbf G)\). For every
	\(b\in\mathcal A_{\mathbf G}\), convexity of \(A\) implies that
	\[
		a^\varepsilon:=a^*+\varepsilon(b-a^*)
	\]
	is admissible for every \(\varepsilon\in[0,1]\). Since \(a^*\) is optimal,
	\[
		J_{\mathbf G}(a^\varepsilon)-J_{\mathbf G}(a^*)\geq 0, \quad \text{for all } \varepsilon\in[0,1].
	\]
	Dividing by \(\varepsilon>0\) and sending \(\varepsilon\downarrow 0\) yields
	\[
		\delta J_{\mathbf G}(a^*)[b-a^*]\geq 0.
	\]
	Hence
	\[
		0 \leq  \int_V \left[ \left\langle \partial_a f(a_v^*,\xi_{v}[a^*]),b_v-a_v^* \right\rangle + \sum_{u\sim v} \left\langle (\D_{\xi} f)_u(a_v^*,\xi_{v}[a^*]),b_u-a_u^* \right\rangle \right]\mu(\md v).
	\]
	We rewrite the second term by applying the mass-transport identity \eqref{eq:graphing-mtp} to
	\[
		\left\langle (\D_{\xi} f)_u(a_v^*,\xi_{v}[a^*]),b_u-a_u^* \right\rangle,
	\]
	which gives
	\[
		\int_V \sum_{u\sim v} \left\langle (\D_{\xi} f)_u(a_v^*,\xi_{v}[a^*]),b_u-a_u^* \right\rangle \mu(\md v) = \int_V \sum_{u\sim v} \left\langle (\D_{\xi} f)_v(a_u^*,\xi_{u}[a^*]),b_v-a_v^* \right\rangle \mu(\md v).
	\]
	Consequently, we deduce that for any \(b\in \mathcal{A}_{\mathbf{G}}\)
	\begin{equation}
		\label{eqn-static-fo}
		0 \leq  \int_V \Bigl\langle \partial_a f(a_v^*,\xi_{v}[a^*]) + \sum_{u\sim v} (\D_{\xi} f)_v(a_u^*,\xi_{u}[a^*]), b_v-a_v^* \Bigr\rangle \mu(\md v).
	\end{equation}
	It remains to derive the pointwise condition.
	For a fixed \(\bar{a}\in A\) and a measurable \(S\subseteq V\), test the integrated inequality with \(b=\bar{a}\1_{S}+a^{*}\1_{S^{c}}\).
	Since \(S\) is arbitrary, by \eqref{eqn-static-fo} there exists a \(\mu\)-full measure set \(U^{\bar{a}}\subseteq V\) such that for any \(v\in U^{\bar{a}}\)
	\begin{equation*}
		\Bigl\langle \partial_a f(a_v^*,\xi_{v}[a^*]) + \sum_{u\sim v} (\D_{\xi} f)_v(a_u^*,\xi_{u}[a^*]), \bar{a}- a^{*}_{v}\Bigr\rangle\geq 0.
	\end{equation*}
	Since \(H\) is separable, there exists a countable dense subset \(\bar{A}\) of \(A\) and a \(\mu\)-full measure set \(\bar{U}\) such that
	the above inequality holds for any \(\bar{a}\in \bar{A}\) and \(v\in \bar{U}\).
	We further deduce by continuity that for any \(\bar{a}\in A\) it holds \(\mu\)-a.e. \(v\)
	\begin{equation*}
		\Bigl\langle \partial_a f(a_v^*,\xi_{v}[a^*]) + \sum_{u\sim v} (\D_{\xi} f)_v(a_u^*,\xi_{u}[a^*]), \bar{a}- a^{*}_{v}\Bigr\rangle\geq 0.
	\end{equation*}
	Finally, if \(a^{*}_{v}\in \operatorname{int}(A)\), then for arbitrary \(h\in H\) we may test the pointwise
	inequality with \(\bar{a}=a_v^*\pm \varepsilon h\) with sufficiently small \(\varepsilon\).
	Hence, we derive
	\[
		\Bigl\langle\partial_a f(a_v^*,\xi_{v}[a^*]) + \sum_{u\sim v} (\D_{\xi} f)_v(a_u^*,\xi_{u}[a^*]),h\Bigr\rangle=0 \text{ for all } h\in H,
	\]
	and therefore \(\partial_a f(a_v^*,\xi_{v}[a^*]) + \sum_{u\sim v} (\D_{\xi} f)_v(a_u^*,\xi_{u}[a^*])=0\) for \(\mu\)-almost every \(v\in V\). This completes
	the proof.
\end{proof}

\section{Proofs of Section~\ref{sec-graph-control}}
\label{sec:proofs-graph-control}
\subsection{Convergence of the optimal values}
A key ingredient of the convergence theorem is the following relaxed control formulation.
We define the space of admissible relaxed controls as the measure space
\[
	\Pi([0,T];A):=\{\pi=\pi(t,\md a)\md t:\pi(t,\cdot)\in\mathscr P(A)\}.
\]
We formulate the relaxed control problem on the extended canonical space \(\mathcal X=C([0,T];\mathbb R)\times\Pi([0,T];A)\) with canonical process \((x,\pi)\).
We equip \(\Pi([0,T];A)\) with the weak topology  and \(\mathcal X\) with the corresponding product topology.
Recall that the controlled state process follows
\begin{equation*}
	X_v(t)=x_v+\int_0^t b(X_v(s),\alpha_v(s))\md s+\int_0^t\sigma(X_v(s),\alpha_v(s))\md W_v(s),
\end{equation*}
where \(\alpha_{v}\) is \(\mathbf{F}^{v}\)-progressively measurable.
We fix \(v\in V\).
By \(\mathcal{R}^{\mathrm{str}}\) we denote the strict control profiles induced by strict controls given by
\begin{equation*}
	\mathcal{R}^{\mathrm{str}}=\{\law(X^{\alpha}_{v},\delta_{\alpha_{v}(t)}(\md a )\md t)\in \mathscr{P}(\mathcal{X}): \alpha\in \mathcal{A}_{\mathbf{G}}([0,T])\}.
\end{equation*}
In particular, since the state process is decentralized, \(\mathcal{R}^{\mathrm{str}}\) does not depend on the underlying graphing \(\mathbf{G}\) and the choice of \(v\).
We define \(\mathcal R\) as the closure of
\(\mathcal R^{\mathrm{str}}\) in the weak topology and refer to it as
the set of relaxed control profiles.

\begin{proof}[Proof of Theorem~\ref{thm-control-conv}]
	\emph{Step 1.}
	We first formulate an associated  graphing optimization problem.
	Let
	\[
		\widehat{\mathcal A}_{\mathbf G}:=\{\Gamma:V(\mathbf G)\to\mathcal R:\Gamma\text{ is measurable}\}.
	\]
	For \(\Gamma\in\widehat{\mathcal A}_{\mathbf G}\), define
	\[
		\widehat J_{\mathbf G}(\Gamma):=\int_V F(\Gamma_{v},\xi_{v}[\Gamma])\mu(\md v),
	\]
	where \(F:\mathcal{R}\times \mathscr{D}(\mathcal{R})\to \mathbb{R}\) is induced by symmetric representatives \((F_{d})_{d=0}^{D}\) given by
	\begin{align*}
		\quad F_d(\gamma_0,\dots,\gamma_d)
		:=\int_{\mathcal X^{d+1}}\Phi_{d}((x_{0},\pi_{0}),\dots, (x_{d},\pi_{d}))\bigotimes_{i=0}^{d}\gamma_i(\md x_i,\md\pi_i),
	\end{align*}
	and
	\begin{equation*}
		\Phi_d\bigl((x_i,\pi_i)_{i=0}^d\bigr):=\int_0^T\int_A f_d(x_0(t),a,x_1(t),\ldots,x_d(t))\pi_0(t,\md a)\md t+g_d(x_0(T),x_1(T),\ldots,x_d(T)).
	\end{equation*}
	We then set
	\begin{equation}
		\label{eqn-relaxed}
		\widehat{\mathbb V}(\mathbf G):=\inf_{\Gamma\in\widehat{\mathcal A}_{\mathbf G}}\widehat J_{\mathbf G}(\Gamma).
	\end{equation}
	The same definition applies to a finite graph \(G\), with the empirical measure in place of \(\mu\).

	\emph{Step 2.}
	We show that \eqref{eqn-relaxed} satisfies the assumptions of Theorem~\ref{thm:value-conv}.
	If \((x_i^n,\pi_i^n)\to(x_i,\pi_i)\) in \(\mathcal X\) for \(i=0,\ldots,d\), then \(x_i^n\to x_i\) uniformly and \(\pi_0^n\to \pi_0\) weakly on \(\Pi([0,T];A)\).
	Since \(f_d\) is bounded and uniformly Lipschitz and \(A\) is compact, the functions
	\[
		(t,a)\mapsto f_d(x_0^n(t),a,x_1^n(t),\ldots,x_d^n(t))
	\]
	converge uniformly to
	\[
		(t,a)\mapsto f_d(x_0(t),a,x_1(t),\ldots,x_d(t)).
	\]
	It follows from the weak convergence of \(\pi_0^n\) that the running-cost term converges.
	The terminal-cost term converges by the uniform convergence of the paths and the continuity of \(g_d\).
	Thus, \(\Phi_d\) is bounded and continuous on \(\mathcal X^{d+1}\).
	Moreover, we note that \(\gamma_{i}^{n}\to \gamma_{i}\) weakly for any \(i=0,\dots,d\) implies that
	\begin{equation*}
		\bigotimes_{i=0}^{d}\gamma_{i}^{n}\to \bigotimes_{i=0}^{d}\gamma_{i}.
	\end{equation*}
	Together with the boundedness and continuity of \(\Phi_{d}\),  we establish that \(F_{d}\) is a bounded and continuous local cost.

	To show the compactness of \(\mathcal{R}\), it suffices to show the tightness of \(\mathcal{R}^{\mathrm{str}}\).
	By Assumption \ref{asmp-control-conv}, \(A\) is compact and hence \(\Pi([0,T]; A)\) is compact.
	Since \(b\) and \(\sigma\) are bounded and uniformly Lipschitz, standard SDE estimates yield
	\begin{equation*}
		\E[|X^{\alpha}_{v}(t)-X^{\alpha}_{v}(s)|^{4}]\leq C |t-s|^{2},
	\end{equation*}
	where \(C\) is independent of the choice of \(\alpha\) and \(v\).
	Therefore, by \citet[Theorem 23.7]{kallenberg21foundations}  the family of the laws of the controlled state is tight in the weak topology.
	Therefore, we deduce that \(\mathcal{R}^{\mathrm{str}}\) is tight and \(\mathcal{R}\) is compact.
	Consequently, applying Theorem~\ref{thm:value-conv} gives
	\[
		\lim_{n\to\infty}\widehat{\mathbb V}(G_n)=\widehat{\mathbb V}(\mathbf G).
	\]

	\emph{Step 3.}
	We show that the relaxed optimization problem has the same value as the original decentralized control problem.
	Every strict decentralized control \(\alpha\in\mathcal A_{\mathbf G}([0,T])\) induces a measurable relaxed profile \(\Gamma^{\alpha}:V\to \mathcal{R}\) as
	\[
		\Gamma_v^{\alpha}:=\law\bigl(X_v^\alpha,\delta_{\alpha_v(t)}(\md a)\md t\bigr).
	\]
	Since the private noises and initial states are independent on \(\{v\}\cup N_{\mathbf{G}}(v)\), the joint law of the state-control pairs  is the product of their marginal laws.
	It follows directly from the definition of the relaxed objective that
	\[
		\widehat J_{\mathbf G}(\Gamma^{\alpha})=J_{\mathbf G}(\alpha),
	\]
	and hence
	\(
	\widehat{\mathbb V}(\mathbf G)\leq\mathbb V(\mathbf G).
	\)

	We prove the reverse inequality.
	Fix \(\Gamma\in\widehat{\mathcal A}_{\mathbf G}\) and \(\varepsilon>0\).
	Let \(d_{\mathcal{R}}\) be a metric on \(\mathcal{R}\) compatible with the weak topology and \(B_{\varepsilon}(\gamma)\) be the \(\varepsilon\)-ball centered at \(\gamma\in \mathcal{R}\).
	Since \(\mathcal R\) is compact and \(\mathcal R^{\mathrm{str}}\) is dense in \(\mathcal R\), there exist \(\gamma^1,\ldots,\gamma^K\in\mathcal R^{\mathrm{str}}\) such that
	\[
		\mathcal R\subseteq\bigcup_{k=1}^K B_\varepsilon(\gamma^k).
	\]
	Choose a Borel measurable map \(q_\varepsilon:\mathcal R\to\{1,\dots,K\}\) satisfying
	\(
	d_{\mathcal R}(\gamma^{q_\varepsilon(\bar{\gamma})},\bar{\gamma})<\varepsilon,\) for any \(\bar{\gamma}\in \mathcal{R}\).
	We construct \(\Gamma^{\varepsilon}:V\to \mathcal{R}^{\mathrm{str}}\) as
	\(
	\Gamma^{\varepsilon}_{v}:= \gamma^{q_{\varepsilon}(\Gamma_{v})},
	\)
	and hence
	\[
		d_{\mathcal R}(\Gamma^{\varepsilon}_{v},\Gamma_v)<\varepsilon\quad \text{ for any } v\in V.
	\]
	Since \(\gamma^{k}\in \mathcal{R}^{\mathrm{str}}\) for each \(k\in\{1,\dots,K\}\), there exist  non-anticipative measurable maps \(\phi^{k}: [0,T]\times\mathbb{R}\times C([0,T]; \mathbb{R})\to A\) associated to the control profile \(\gamma^k\).
	We  then define the associated strict control \(\alpha^{\varepsilon,\Gamma}:V\times\Omega\times [0,T]\to A\) by
	\[
		\alpha_v^{\varepsilon,\Gamma}(t):=\phi^{q_{\varepsilon}(\Gamma_{v})}(t,x_v,W_v).
	\]
	We note that \(\alpha^{\varepsilon,\Gamma}\) is a jointly measurable decentralized control, and in particular for every \(v\)
	\[
		\law\bigl(X_v^{\alpha^{\varepsilon,\Gamma}},\delta_{\alpha_v^{\varepsilon,\Gamma}(t)}(\md a)\md t\bigr)=\Gamma^{\varepsilon}_{v}.
	\]
	Since the local initial states and driving noises are independent on every closed neighborhood and the state dynamics are decentralized, the corresponding state-control pairs are jointly independent on \(\{v\}\cup N_{\mathbf G}(v)\).
	Therefore, we deduce
	\(
	J_{\mathbf G}(\alpha^{\varepsilon,\Gamma})=\widehat J_{\mathbf G}(\Gamma^{\varepsilon}).
	\)

	By the continuity established in \emph{Step 2} and the compactness of \(\mathcal R\), the family \((F_d)_{d=0}^D\) is uniformly continuous.
	Hence, there exists a modulus \(\omega\), independent of the graphing \(\mathbf{G}\) and of \(\Gamma\), with \(\omega(r)\to0\) as \(r\to0\), such that
	\[
		\left|\widehat J_{\mathbf G}(\Gamma^{\varepsilon})-\widehat J_{\mathbf G}(\Gamma)\right|\leq\omega(\varepsilon).
	\]
	For every relaxed control profile \(\Gamma\) and every \(\varepsilon>0\)
	\begin{equation*}
		\mathbb{V}(\mathbf{G})\leq J_{\mathbf{G}}(\alpha^{\varepsilon,\Gamma})=\widehat{J}_{\mathbf{G}}(\Gamma^{\varepsilon})\leq \widehat{J}_{\mathbf{G}}(\Gamma)+\omega(\varepsilon).
	\end{equation*}
	Letting \(\varepsilon\downarrow0\) and then taking the infimum over \(\Gamma\in\widehat{\mathcal A}_{\mathbf G}\) yields \(\mathbb{V}(\mathbf{G})\leq \widehat{\mathbb{V}}(\mathbf{G})\).
	Therefore, we deduce
	\(
	\widehat{\mathbb V}(\mathbf G)=\mathbb V(\mathbf G)
	\)
	for any graphing \(\mathbf{G}\).
	Combining this with \emph{Step 2} we deduce
	\[
		\lim_{n\to\infty}\mathbb V(G_n)=\lim_{n\to\infty}\widehat{\mathbb V}(G_n)=\widehat{\mathbb V}(\mathbf G)=\mathbb V(\mathbf G).
	\]
\end{proof}

\subsection{First variation and linearization}
Let \(\alpha,\beta\in\mathcal A_{\mathbf G}([0,T])\), and set \(h:=\beta-\alpha\).
For \(\varepsilon\in[0,1]\), define
\[
	\alpha^\varepsilon:=\alpha+\varepsilon h.
\]
By convexity of \(A\), \(\alpha^\varepsilon\in\mathcal A_{\mathbf G}([0,T])\).
Let \(X^\varepsilon:=X^{\alpha^\varepsilon}\) and \(X:=X^\alpha\).
We define the first variation process \(\eta^{h}\) by
\begin{equation}
	\label{eqn-first-variation}
	\left\{ \begin{aligned}
		\md  \eta^{h}_{v}(t) & = \Bigl[\partial_{x}b(X_{v}(t), \alpha_{v}(t)) \eta^{h}_{v}(t) +\partial_{a}b(X_{v}(t), \alpha_{v}(t))h_{v}(t) \Bigr]\md t                       \\
		                     & \quad + \Bigl[\partial_{x}\sigma(X_{v}(t), \alpha_{v}(t))\eta^{h}_{v}(t)+\partial_{a}\sigma(X_{v}(t), \alpha_{v}(t))h_{v}(t)	\Bigr]\md W_{v}(t), \\
		\eta^{h}_{v}(0)      & =0.
	\end{aligned} \right.
\end{equation}
Since  the state equations are distributed, we obtain the following estimate from the standard SDE estimates.
\begin{prop}
	\label{prop-first-variation}
	Under Assumption \ref{asmp-control}, \eqref{eqn-first-variation} admits a unique strong solution \(\eta^{h}\).
	Moreover, we have
	\begin{equation*}
		\int_{V}\E\biggl[\sup_{0\leq t\leq T}|\eta^{h}_{v}(t)|^{2}\biggr]\mu(\md v)<\infty,
	\end{equation*}
	and
	\begin{equation}
		\label{eqn-remainder}
		\lim_{\varepsilon\to 0}\frac{1}{\varepsilon^{2}}\int_{V} \E\biggl[\sup_{0\leq t\leq T}\bigl|X^{\varepsilon}_{v}(t)-X_{v}(t)-\varepsilon \eta^{h}_{v}(t)\bigr|^{2}\biggr]\mu(\md v)	=0.
	\end{equation}
\end{prop}

We then compute the first variation of \(J_{\mathbf{G}}\).
We write \(\theta_{v}(t)=(X_{v}(t), \alpha_{v}(t), \xi_{v}[X](t))\).
\begin{prop}
	\label{prop-var-J}
	Under Assumption \ref{asmp-control}, the G\^ateaux derivative of \(J_{\mathbf{G}}\) at \(\alpha\) in the direction \(h\) exists and is given by
	\begin{align}
		\label{eqn-var-J}
		\delta J_{\mathbf{G}}(\alpha)[h] & =\int_{V} \E\biggl[\int_{0}^{T} \Bigl(\partial_{x}f(\theta_{v}(t))\eta^{h}_{v}(t)+\partial_{a}f(\theta_{v}(t))h_{v}(t) \nonumber                                                 \\
			                                               & \qquad\qquad\qquad\qquad+\sum_{u\sim v} (\D_{\xi}f)_{v}(\theta_{u}(t))\eta_{v}^{h}(t)\Bigr)\md t\biggr]\mu(\md v) \\
		                                 & \quad +\int_{V} \E\biggl[\Bigl(\partial_{x}g(X_{v}(T),\xi_{v}[X](T))+ \sum_{u\sim v}(\D_{\xi}g)_{v}(X_{u}(T),\xi_{u}[X](T))\Bigr)\eta_{v}^{h}(T)\biggr]\mu(\md v). \nonumber
	\end{align}
\end{prop}
\begin{proof}
	\emph{Step 1.}
	We write
	\[
		\delta X_{v}^{\varepsilon}(t):=\frac{X_{v}^{\varepsilon}(t)-X_{v}(t)}{\varepsilon} \text{ and } R_{v}^{\varepsilon}(t):=\delta X_{v}^{\varepsilon}(t)-\eta_{v}^{h}(t).
	\]
	For \(v\in V\), \(t\in[0,T]\), and \(\lambda\in[0,1]\), we set
	\[
		\theta_{v}^{\varepsilon}(t,\lambda):=\Bigl(X_{v}(t)+\lambda\bigl(X_{v}^{\varepsilon}(t)-X_{v}(t)\bigr),\alpha_{v}(t)+\lambda\varepsilon h_{v}(t),\xi_{v}[X+\lambda(X^{\varepsilon}-X)](t)\Bigr).
	\]
	We first expand the running cost.
	Set
	\[
		\delta f_{v}^{\varepsilon}(t):=\frac{1}{\varepsilon}(f(X_{v}^{\varepsilon}(t),\alpha_{v}^{\varepsilon}(t),\xi_{v}[X^{\varepsilon}](t))-f(X_{v}(t),\alpha_{v}(t),\xi_{v}[X](t))).
	\]
	By the fundamental theorem of calculus, we obtain
	\begin{equation*}
		\delta f_{v}^{\varepsilon}(t)=\int_{0}^{1}\Biggl[ \partial_{x}f(\theta_{v}^{\varepsilon}(t,\lambda))\delta X_{v}^{\varepsilon}(t) + \partial_{a}f(\theta_{v}^{\varepsilon}(t,\lambda))h_{v}(t)+ \sum_{u\sim v} (\D_{\xi}f)_{u}(\theta_{v}^{\varepsilon}(t,\lambda)) \delta X_{u}^{\varepsilon}(t) \Biggr]\md\lambda.
	\end{equation*}
	Subtracting the first-order term at \(\theta_{v}(t)\), and using \(\delta X_{v}^{\varepsilon}=\eta_{v}^{h}+R_{v}^{\varepsilon}\), we obtain
	\begin{align*}
		\delta f_{v}^{\varepsilon}(t) & =\partial_{x}f(\theta_{v}(t))\eta_{v}^{h}(t)+\partial_{a}f(\theta_{v}(t))h_{v}(t)+\sum_{u\sim v} (\D_{\xi}f)_{u}(\theta_{v}(t))\eta_{u}^{h}(t) +\rho_{v}^{\varepsilon,f}(t),
	\end{align*}
	where
	\begin{align*}
		\rho_{v}^{\varepsilon,f}(t) & = \int_{0}^{1}\Bigl(\partial_{x}f(\theta_{v}^{\varepsilon}(t,\lambda))-\partial_{x}f(\theta_{v}(t))\Bigr)\eta_{v}^{h}(t)\md\lambda  + \int_{0}^{1}\partial_{x}f(\theta_{v}^{\varepsilon}(t,\lambda))R_{v}^{\varepsilon}(t)\md\lambda \\
		                            & \quad + \int_{0}^{1}\Bigl(\partial_{a}f(\theta_{v}^{\varepsilon}(t,\lambda))-\partial_{a}f(\theta_{v}(t))\Bigr)h_{v}(t)\md\lambda                                                                                                    \\
		                            & \quad + \sum_{u\sim v}\int_{0}^{1}  \bigl[(\D_{\xi}f)_{u}(\theta_{v}^{\varepsilon}(t,\lambda))-(\D_{\xi}f)_{u}(\theta_{v}(t))\bigr] \eta_{u}^{h}(t) \md\lambda                                                                       \\
		                            & \quad + \sum_{u\sim v}\int_{0}^{1}  (\D_{\xi}f)_{u}(\theta_{v}^{\varepsilon}(t,\lambda)) R_{u}^{\varepsilon}(t) \md\lambda.
	\end{align*}
	Since the derivatives of \(f\) are bounded and continuous, and
	\(
	\theta_{v}^{\varepsilon}(t,\lambda)\to \theta_{v}(t)
	\)
	for \( \md \mu\otimes \md \P \otimes \md t\)-a.e.\ \((v,\omega, t)\), it follows from  Proposition \ref{prop-first-variation} and dominated convergence that, as \(\varepsilon\to 0\),
	\begin{equation}
		\label{eqn-rho-f-small}
		\int_{V}\E\biggl[\int_{0}^{T}|\rho_{v}^{\varepsilon,f}(t)|\md t\biggr]\mu(\md v)\longrightarrow 0.
	\end{equation}
	For the terminal cost, similarly we define
	\[
		\delta g_{v}^{\varepsilon}:= \frac{1}{\varepsilon}(g(X_{v}^{\varepsilon}(T),\xi_{v}[X^{\varepsilon}](T))-g(X_{v}(T),\xi_{v}[X](T))).
	\]
	Arguing exactly as above, we obtain
	\begin{align*}
		\delta g_{v}^{\varepsilon} & = \partial_{x}g(X_{v}(T),\xi_{v}[X](T))\eta_{v}^{h}(T) + \sum_{u\sim v}(\D_{\xi}g)_{u}(X_{v}(T),\xi_{v}[X](T))\eta_{u}^{h}(T) + \rho_{v}^{\varepsilon,g},
	\end{align*}
	where
	\begin{equation}
		\label{eqn-rho-g-small}
		\int_{V}\E\bigl[|\rho_{v}^{\varepsilon,g}|\bigr]\mu(\md v)\longrightarrow 0 \text{ as } \varepsilon\to 0.
	\end{equation}
	Combining \eqref{eqn-rho-f-small} and \eqref{eqn-rho-g-small}, we deduce that
	\begin{align}
		\label{eqn-var-cost-unsym}
		\delta J_{\mathbf{G}}(\alpha)[h] & =\int_{V}\E\biggl[\int_{0}^{T}\Bigl(\partial_{x}f(\theta_{v}(t))\eta^{h}_{v}(t)+\partial_{a}f(\theta_{v}(t))h_{v}(t) \nonumber                                                    \\
			                                              & \qquad\qquad\qquad\qquad+\sum_{u\sim v} (\D_{\xi}f)_{u}(\theta_{v}(t))\eta_{u}^{h}(t)\Bigr)\md t\biggr]\mu(\md v) \\
		                                 & \quad +\int_{V}\E\biggl[\partial_{x}g(X_{v}(T),\xi_{v}[X](T))\eta^{h}_{v}(T)+\sum_{u\sim v}(\D_{\xi}g)_{u}(X_{v}(T),\xi_{v}[X](T))\eta_{u}^{h}(T)\biggr]\mu(\md v). \nonumber
	\end{align}
	\emph{Step 2.}
	We claim that the interaction terms in \eqref{eqn-var-cost-unsym} are integrable, so that the mass transport identity applies. Indeed, by boundedness of \(\D_{\xi}f\) and \(\D_{\xi}g\),  and Proposition \ref{prop-first-variation},
	\begin{align*}
		 & \quad \int_{V}\E\biggl[\int_{0}^{T}\sum_{u\sim v}\bigl|(\D_{\xi}f)_{u}(\theta_{v}(t))\bigr||\eta_{u}^{h}(t)|\md t\biggr]\mu(\md v) \\
		 & \leq C\int_{V}\E\biggl[\int_{0}^{T}\sum_{u\sim v}|\eta_{u}^{h}(t)|\md t\biggr]\mu(\md v)<\infty,
	\end{align*}
	and similarly for the terminal term.
	Therefore, by the mass transport identity,
	\begin{equation*}
		\int_{V}\E\biggl[\sum_{u\sim v} (\D_{\xi}f)_{u}(\theta_{v}(t))\eta_{u}^{h}(t)\biggr]\mu(\md v) = \int_{V}\E\biggl[\sum_{u\sim v} (\D_{\xi}f)_{v}(\theta_{u}(t))\eta_{v}^{h}(t)\biggr]\mu(\md v),
	\end{equation*}
	and
	\begin{equation*}
		\int_{V}\E\biggl[\sum_{u\sim v}(\D_{\xi}g)_{u}(X_{v}(T),\xi_{v}[X](T))\eta_{u}^{h}(T)\biggr]\mu(\md v)  = \int_{V}\E\biggl[\sum_{u\sim v}(\D_{\xi}g)_{v}(X_{u}(T),\xi_{u}[X](T))\eta_{v}^{h}(T)\biggr]\mu(\md v).
	\end{equation*}
	Substituting above into \eqref{eqn-var-cost-unsym} yields \eqref{eqn-var-J}.
\end{proof}

\subsection{Stochastic maximum principle}
\begin{proof}[Proof of Proposition~\ref{prop-bsde-wellposed}]
	Recall that \(\mathbf F\) is the completed filtration generated by \((\zeta_{1},\dots,\zeta_{D^{2}+1})\) and \(B=(B_{1},\dots,B_{D^{2}+1})\), and that \(W_{v}=B_{c(v)}\).
	Since the initial variables are independent of the driving noise \(B\), the filtration \(\mathbf F\) has the martingale representation property with respect to \(B\).

	Fix an admissible pair \((X,\alpha)\).
	For \(v\in V\), we define the terminal condition
	\[
		\Psi_v:=\partial_xg(X_v(T),\xi_v[X](T))+\sum_{u\sim v}(\D_\xi g)_v(X_u(T),\xi_u[X](T))
	\]
	and the exogenous part of the driver
	\[
		\ell_v(t):=\partial_xf(\theta_v(t))+\sum_{u\sim v}(\D_\xi f)_v(\theta_u(t)).
	\]
	Moreover, we set
	\[
		\beta_v(t):=\partial_xb(X_v(t),\alpha_v(t)),\qquad \kappa_v(t):=\partial_x\sigma(X_v(t),\alpha_v(t)).
	\]
	Since
	\(
	\partial_xH(\theta_v(t),y,z)=\partial_xf(\theta_v(t))+\beta_v(t)y+\kappa_v(t)z,
	\)
	the driver in \eqref{eqn-bsde} for vertex \(v\) is
	\[
		\ell_v(t)+\beta_v(t)y+\kappa_v(t)z.
	\]
	For each \(v\in V\), we consider the \((D^{2}+1)\)-dimensional Brownian BSDE
	\[
		\widetilde Y_v(t)=\Psi_v+\int_t^T\bigl(\ell_v(s)+\beta_v(s)\widetilde Y_v(s)+\kappa_v(s)\widetilde Z_v^{c(v)}(s)\bigr)\md s-\sum_{i=1}^{D^{2}+1}\int_t^T\widetilde Z_v^i(s)\md B_i(s).
	\]
	The processes \(\beta_v\) and \(\kappa_v\) are uniformly bounded, while \(\Psi_v\) and \(\ell_v\) are uniformly square-integrable by Assumption~\ref{asmp-control} and the uniform degree bound.
	Therefore, the classical Lipschitz BSDE theory yields a unique solution
	\[
		(\widetilde Y_v,\widetilde Z_v)\in \mathbb{S}^2\times \mathbb{H}^2
	\]
	for every \(v\) and every time horizon \(T\).
	We take \(Y_v:=\widetilde Y_v, Z_v:=\widetilde Z_v^{c(v)},\) and \(N_v(t):=\sum_{i\neq c(v)}\int_0^t\widetilde Z_v^i(s)\md B_i(s).\)
	Since \(W_v=B_{c(v)}\), we have
	\(
	[N_v,W_v]=0
	\) by construction,
	so \(N_v\) is strongly orthogonal to \(W_v\).
	Moreover,
	\[
		-\sum_{i=1}^{D^{2}+1}\int_t^T\widetilde Z_v^i(s)\md B_i(s)=-\int_t^TZ_v(s)\md W_v(s)+N_v(t)-N_v(T).
	\]
	It follows that \((Y_v,Z_v,N_v)\) satisfies \eqref{eqn-bsde}.
	The standard a priori estimate for Lipschitz BSDEs gives a constant \(C\), independent of \(v\), such that
	\[
		\E\biggl[\sup_{0\leq t\leq T}|Y_v(t)|^2+\int_0^T|Z_v(t)|^2\md t+[N_v]_T\biggr]\leq C\E\biggl[|\Psi_v|^2+\int_0^T|\ell_v(t)|^2\md t\biggr]\leq C.
	\]
	Integrating over \(V\) yields
	\[
		(Y,Z,N)\in \mathbb{S}_{\mathbf G}^2\times \mathbb{H}_{\mathbf G}^2\times \mathbb{M}_{\mathbf G}^{2,\perp}.
	\]
	The solution of the \((D^{2}+1)\)-dimensional BSDE is jointly measurable in \((v,t,\omega)\), since \(X,\alpha\) and the coloring \(c\) are measurable.

	It remains to prove uniqueness.
	Let \((Y,Z,N)\) be any solution of \eqref{eqn-bsde}.
	By the martingale representation property of \(\mathbf F\), there exist predictable processes \((Z_v^i)_{i\neq c(v)}\) such that
	\[
		N_v(t)=\sum_{i\neq c(v)}\int_0^tZ_v^i(s)\md B_i(s),
	\]
	where the \(B_{c(v)}\)-component vanishes because \(N_v\) is strongly orthogonal to \(W_v\).
	Setting \(Z_v^{c(v)}:=Z_v\), the pair \((Y_v,(Z_v^1,\ldots,Z_v^{D^{2}+1}))\) solves the \((D^{2}+1)\)-dimensional BSDE above.
	Its uniqueness  implies the uniqueness of \((Y_v,Z_v,N_v)\), and hence of the graphing BSDE.
\end{proof}

\begin{proof}[Proof of Lemma \ref{lem-gateaux}]
	Since both \(Y_{v}\)  and \(\eta_{v}^{h}\) are semimartingales, It\^o's formula gives
	\begin{equation}
		\label{eqn-ito}
		\md(Y_{v}\eta_{v}^{h})=Y_{v}\md \eta_{v}^{h}+\eta_{v}^{h}\md Y_{v}+\md [Y_{v},\eta_{v}^{h}].
	\end{equation}
	Recall that
	\begin{align*}
		\md  \eta^{h}_{v}(t) & = \Bigl[\partial_{x}b(X_{v}(t), \alpha_{v}(t)) \eta^{h}_{v}(t) +\partial_{a}b(X_{v}(t), \alpha_{v}(t))h_{v}(t) \Bigr]\md t                       \\
		                     & \quad + \Bigl[\partial_{x}\sigma(X_{v}(t), \alpha_{v}(t))\eta^{h}_{v}(t)+\partial_{a}\sigma(X_{v}(t), \alpha_{v}(t))h_{v}(t)	\Bigr]\md W_{v}(t),
	\end{align*}
	Since \(N_{v}\) is orthogonal to \(W_{v}\), substituting the above expressions into \eqref{eqn-ito}, we obtain
	\begin{align*}
		 & \quad \int_{V}\E\bigl[Y_{v}(T)\eta_{v}^{h}(T)\bigr]\mu(\md v)                                                                                                                                                         \\
		 & =\int_{V}\E\biggl[\int_{0}^{T}\partial_{a}H(\theta_{v}(t),Y_{v}(t),Z_{v}(t)) h_{v}(t)\md t\biggr]\mu(\md v)                                                                                                           \\
		 & \quad -\int_{V}\E\biggl[\int_{0}^{T}\Bigl(\partial_{x}f(\theta_{v}(t))\eta^{h}_{v}(t)+\partial_{a}f(\theta_{v}(t))h_{v}(t)+\sum_{u\sim v} (\D_{\xi}f)_{v}(\theta_{u}(t))\eta_{v}^{h}(t) \Bigr)\md t\biggr]\mu(\md v).
	\end{align*}
	Combining this with Proposition \ref{prop-var-J} yields the desired identity.
\end{proof}

\begin{proof}[Proof Theorem \ref{thm-necessary-mp}]
	Fix \(\alpha\in \mathcal{A}_{\mathbf{G}}([0,T])\), and for \(\varepsilon\in[0,1]\) define
	\[
		\alpha^{\varepsilon}:=\alpha^{*}+\varepsilon(\alpha-\alpha^{*}).
	\]
	By convexity of \(A\), \(\alpha^{\varepsilon}\in \mathcal{A}_{\mathbf{G}}([0,T])\).
	The optimality of \(\alpha^{*}\) gives
	\[
		0\leq \frac{J_{\mathbf{G}}(\alpha^{\varepsilon})-J_{\mathbf{G}}(\alpha^{*})}{\varepsilon}.
	\]
	Letting \(\varepsilon\downarrow 0\) and applying Lemma \ref{lem-gateaux} with \(h=\alpha-\alpha^{*}\), we obtain
	\begin{equation}
		\label{eqn-global-var-ineq}
		0\leq\int_{V} \E\biggl[\int_{0}^{T}\partial_{a}H(\theta_{v}^{*}(t),Y_{v}^{*}(t),Z_{v}^{*}(t))\cdot\bigl(\alpha_{v}(t)-\alpha_{v}^{*}(t)\bigr)\md t\biggr]\mu(\md v).
	\end{equation}
	We now pass from the integral inequality to the pointwise one.
	We fix \(a\in A\).
	Let \(S\) be a measurable subset of \(V\times[0,T]\times\Omega\) such that for any \(v \in V\)  the section \(S_{v}=\{(t,\omega)| (v,t,\omega)\in S\}\) is progressively measurable with respect to \(\mathbf{F}^{v}\).
	Define
	\[
		\widetilde \alpha_{v}(t,\omega):= \alpha_{v}^{*}(t,\omega)\1_{S^{c}}(v,t,\omega)+ a \1_{S}(v,t,\omega).
	\]
	Then \(\widetilde\alpha\in\mathcal A_{\mathbf G}([0,T])\).
	Applying \eqref{eqn-global-var-ineq} with \(\widetilde \alpha\) in place of \(\alpha\) yields
	\[
		0\leq\int_{V}\E\biggl[\int_{0}^{T}\partial_{a}H(X_v^*(t),\alpha^{*}_{v}(t),\xi_v[X^{*}](t),Y_v^*(t),Z_v^*(t))\cdot\bigl(a-\alpha_{v}^{*}(t)\bigr) \1_{S}(v,t,\omega)\md t\biggr]\mu(\md v).
	\]
	Since this holds for every such \(S\), conditioning on \(\mathbf{F}^{v}\) it follows that
	\[
		(v,t,\omega)\longmapsto \E[\partial_{a}H(X_v^*(t),\alpha^{*}_{v}(t),\xi_v[X^{*}](t),Y_v^*(t),Z_v^*(t))|\mathcal{F}_{t}^{v}](t,\omega)\cdot\bigl(a-\alpha_{v}^{*}(t,\omega)\bigr)
	\]
	is nonnegative on a \(\md t\otimes \md \mu\otimes \md \P\)-full measure set \(U^{a}\).
	Since \(A\subseteq \mathbb{R}\) is separable, we can take a countable dense subset of \(A\), and by continuity we deduce that there exists a \(\md t\otimes \md \mu\otimes \md \P\)-full measure set \(U\) on which \eqref{eqn-mp-ineq} holds for any \(a\in A\).
	In particular, if \(\alpha^{*}_{v}(t)\in \operatorname{int}(A)\), we have
	\begin{equation*}
		\E\Bigl[\partial_{a}H(X_v^*(t),\alpha^{*}_{v}(t),\xi_v[X^{*}](t),Y_{v}^{*}(t),Z_{v}^{*}(t))\Big |\mathcal{F}^{v}_{t} \Bigr]=0.
	\end{equation*}
\end{proof}

\begin{proof}[Proof of Theorem~\ref{thm-sufficient-mp}]
	Let \(\alpha\in\mathcal A_{\mathbf G}([0,T])\) be arbitrary, and let \(X\) be the associated state process.
	Set
	\[
		\Delta X_v(t):=X_v(t)-X_v^*(t),\qquad \Delta\alpha_v(t):=\alpha_v(t)-\alpha_v^*(t).
	\]
	As previously we write
	\[
		\theta_v(t):=(X_v(t),\alpha_v(t),\xi_v[X](t)),\qquad \theta_v^*(t):=(X_v^*(t),\alpha_v^*(t),\xi_v[X^*](t)).
	\]
	For convenience, define
	\[
		\Lambda_v^*(t):=\partial_xH(\theta_v^*(t),Y_v^*(t),Z_v^*(t))+\sum_{u\sim v}(\D_\xi f)_v(\theta_u^*(t))\text{ and }
		\Psi_v^*(t):=\partial_aH(\theta_v^*(t),Y_v^*(t),Z_v^*(t)).
	\]
	Thus, the adjoint equation can be written as
	\[
		\md Y_v^*(t)=-\Lambda_v^*(t)\md t+Z_v^*(t)\md W_v(t)+\md N_v^*(t).
	\]
	\emph{Step 1.}
	Fix \(v\in V\).
	By the convexity of  \(g\),
	\begin{align*}
		 & \quad g(X_v(T),\xi_v[X](T))-g(X_v^*(T),\xi_v[X^*](T))                                                                 \\
		 & \geq\partial_xg(X_v^*(T),\xi_v[X^*](T))\Delta X_v(T)+\sum_{u\sim v}(\D_\xi g)_u(X_v^*(T),\xi_v[X^*](T))\Delta X_u(T).
	\end{align*}
	The terms above are integrable by the boundedness of the derivatives, the degree bound, and the square-integrability of the state processes.
	Integrating over \(V\), taking expectations, and applying the mass-transport identity to the second term yield
	\begin{align*}
		 & \quad \int_V\E\Bigl[g(X_v(T),\xi_v[X](T))-g(X_v^*(T),\xi_v[X^*](T))\Bigr]\mu(\md v)                                                                    \\
		 & \geq\int_V\E\Biggl[\Biggl(\partial_xg(X_v^*(T),\xi_v[X^*](T))+\sum_{u\sim v}(\D_\xi g)_v(X_u^*(T),\xi_u[X^*](T))\Biggr)\Delta X_v(T)\Biggr]\mu(\md v).
	\end{align*}
	By the terminal condition of the adjoint BSDE
	\[
		Y_v^*(T)=\partial_xg(X_v^*(T),\xi_v[X^*](T))+\sum_{u\sim v}(\D_\xi g)_v(X_u^*(T),\xi_u[X^*](T)),
	\]
	we derive
	\begin{equation}\label{eqn-sufficient-terminal}
		\int_V\E\Bigl[g(X_v(T),\xi_v[X](T))-g(X_v^*(T),\xi_v[X^*](T))\Bigr]\mu(\md v)\geq\int_V\E\bigl[Y_v^*(T)\Delta X_v(T)\bigr]\mu(\md v).
	\end{equation}
	\emph{Step 2.}
	Fix \(t\in[0,T]\) and \(v\in V\).
	By Assumption~\ref{asmp-control-convex}(ii),  \(H(\cdot,\cdot,\cdot,Y_v^*(t),Z_v^*(t))\) is convex.
	Hence, we have
	\begin{align*}
		 & \quad H(\theta_v(t),Y_v^*(t),Z_v^*(t))-H(\theta_v^*(t),Y_v^*(t),Z_v^*(t))                                                   \\
		 & \geq\partial_xH(\theta_v^*(t),Y_v^*(t),Z_v^*(t))\Delta X_v(t)+\partial_aH(\theta_v^*(t),Y_v^*(t),Z_v^*(t))\Delta\alpha_v(t) \\
		 & \quad+\sum_{u\sim v}(\D_\xi H)_u(\theta_v^*(t),Y_v^*(t),Z_v^*(t))\Delta X_u(t).
	\end{align*}
	Since \(b\) and \(\sigma\) do not depend on the local aggregate, we have
	\(
	\D_\xi H=\D_\xi f.
	\)
	Integrating the preceding convexity inequality over \(V\), taking expectations, and applying the mass-transport identity give
	\begin{align}
		 & \quad \int_V\E\Bigl[H(\theta_v(t),Y_v^*(t),Z_v^*(t))-H(\theta_v^*(t),Y_v^*(t),Z_v^*(t))\Bigr]\mu(\md v)\nonumber \\
		 & \geq\int_V\E\Bigl[\Lambda_v^*(t)\Delta X_v(t)+\Psi_v^*(t)\Delta\alpha_v(t)\Bigr]\mu(\md v).
		\label{eqn-sufficient-H-convexity}
	\end{align}
	\emph{Step 3.}
	We note that  by Assumption~\ref{asmp-control-convex}
	\[ a\mapsto H(X^{*}_{v}(t),a, \xi_{v}[X^{*}](t), Y^{*}_{v}(t), Z^{*}_{v}(t)) \text{ is convex.}\]
	Moreover, recall
	\[
		\Psi_v^*(t)=\partial_a H(\theta_v^*(t),Y_v^*(t),Z_v^*(t)).
	\]
	Together with the minimum condition \eqref{eqn-pointwise-min} and the first-order condition for convex minimization, we deduce that for any \(a\in A\)
	\[
		\E\bigl[\Psi_v^*(t) | \mathcal F_t^v\bigr]\bigl(a-\alpha_v^*(t)\bigr)\geq0,
	\]
	for \(\md t\otimes\mu(\md v)\otimes\P\)-a.e.\ \((t,v,\omega)\).
	Since \(\alpha_v(t)\) is \(A\)-valued and \(\mathcal F_t^v\)-measurable, taking \(a=\alpha_v(t)\) gives
	\[
		\E\bigl[\Psi_v^*(t)\Delta\alpha_v(t)\bigr]=\E\bigl[\E\bigl[\Psi_v^*(t)|\mathcal{F}_t^v\bigr]\Delta\alpha_v(t)\bigr]\geq0.
	\]
	Combining this with \eqref{eqn-sufficient-H-convexity}, we obtain
	\begin{equation}\label{eqn-sufficient-H-reduced}
		\int_V\E\Bigl[H(\theta_v(t),Y_v^*(t),Z_v^*(t))-H(\theta_v^*(t),Y_v^*(t),Z_v^*(t))\Bigr]\mu(\md v)\geq\int_V\E\bigl[\Lambda_v^*(t)\Delta X_v(t)\bigr]\mu(\md v).
	\end{equation}

	\emph{Step 4.}
	We set
	\[
		\Delta b_v(t):=b(X_v(t),\alpha_v(t))-b(X_v^*(t),\alpha_v^*(t)),\qquad\Delta\sigma_v(t):=\sigma(X_v(t),\alpha_v(t))-\sigma(X_v^*(t),\alpha_v^*(t)).
	\]
	Using the definition
	\[
		H(x,a,\xi,y,z)=b(x,a)y+\sigma(x,a)z+f(x,a,\xi),
	\]
	the inequality \eqref{eqn-sufficient-H-reduced} becomes
	\begin{equation}\label{eqn-sufficient-running}
		\int_V\E\bigl[f(\theta_v(t))-f(\theta_v^*(t))\bigr]\mu(\md v)\geq\int_V\E\Bigl[\Lambda_v^*(t)\Delta X_v(t)-Y_v^*(t)\Delta b_v(t)-Z_v^*(t)\Delta\sigma_v(t)\Bigr]\mu(\md v).
	\end{equation}
	On the other hand,
	\[
		\md\Delta X_v(t)=\Delta b_v(t)\md t+\Delta\sigma_v(t)\md W_v(t),\qquad \Delta X_v(0)=0.
	\]
	Applying It\^o's formula to \(Y_v^*(t)\Delta X_v(t)\), using
	\[
		\md Y_v^*(t)=-\Lambda_v^*(t)\md t+Z_v^*(t)\md W_v(t)+\md N_v^*(t)
	\]
	and \([N_v^*,W_v]=0\), yields
	\[
		\E\bigl[Y_v^*(T)\Delta X_v(T)\bigr]=\E\left[\int_0^T\Bigl(Y_v^*(t)\Delta b_v(t)-\Lambda_v^*(t)\Delta X_v(t)+Z_v^*(t)\Delta\sigma_v(t)\Bigr)\md t\right].
	\]
	Integrating \eqref{eqn-sufficient-running} over \(t\), we therefore obtain
	\[
		\int_V\E\left[\int_0^T\bigl(f(\theta_v(t))-f(\theta_v^*(t))\bigr)\md t\right]\mu(\md v)\geq-\int_V\E\bigl[Y_v^*(T)\Delta X_v(T)\bigr]\mu(\md v).
	\]
	Combining this with the terminal estimate \eqref{eqn-sufficient-terminal} gives
	\[
		J_{\mathbf G}(\alpha)-J_{\mathbf G}(\alpha^*)\geq0.
	\]
	Since \(\alpha\in\mathcal A_{\mathbf G}([0,T])\) was arbitrary, \(\alpha^*\) is optimal.
\end{proof}

\bibliography{mybib}

\end{document}